\pdfoutput=1
\documentclass[11pt]{article}

\usepackage{amsmath,amssymb,amsthm}
\usepackage{etoolbox}
\usepackage[margin=1.15in]{geometry}
\usepackage{multicol}
\usepackage[colorlinks=true,linkcolor=blue,citecolor=blue,urlcolor=blue]{hyperref}

\newtheorem{theorem}{Theorem}[section]
\newtheorem{lemma}[theorem]{Lemma}
\newtheorem{proposition}[theorem]{Proposition}
\newtheorem{corollary}[theorem]{Corollary}
\theoremstyle{definition}
\newtheorem{definition}[theorem]{Definition}
\newtheorem{example}[theorem]{Example}
\newtheorem{question}[theorem]{Question}
\newif\ifstatementqed \statementqedtrue
\newcommand{\noqed}{\global\statementqedfalse}
\newcommand{\statementend}{\ifstatementqed\qed\fi\global\statementqedtrue}
\AtEndEnvironment{example}{\statementend}
\makeatletter \@beginparpenalty=10000 \makeatother
\newcommand{\Seq}{\mathbf{Seq}}
\newcommand{\QCB}{\mathbf{QCB}}
\newcommand{\CGH}{\mathbf{CGH}}
\newcommand{\Top}{\mathbf{Top}}
\newcommand{\Clopen}{\mathrm{Clopen}}
\newcommand{\ev}{\mathrm{ev}}
\newcommand{\id}{\mathrm{id}}
\newcommand{\N}{\mathbb{N}}
\newcommand{\NInf}{\mathbb{N}_\infty}
\newcommand{\R}{\mathbb{R}}
\newcommand{\Q}{\mathbb{Q}}
\newcommand{\Z}{\mathcal{Z}}
\newcommand{\Cat}{\mathcal{C}}
\newcommand{\Gen}{\mathcal{G}}
\newcommand{\Sierp}{\mathcal{S}}
\newcommand{\llz}{\ll_{\Z}}
\newcommand{\clz}{\mathrm{cl}_{\Z X}}

\title{Boolean compactness}
\date{\today}
\author{Mart\'in Escard\'o \\ \small School of Computer Science,
  University of Birmingham, UK \and Ruxandra Icleanu \\ \small
  Department of Computer Science, University of Oxford, UK}

\begin{document}

\maketitle

\begin{abstract}
We say that a space~$X$ in a cartesian closed category of topological
spaces is \emph{boolean compact} if the universal quantifier
$2^X \to 2$ is continuous, where $2$ is the two-point discrete space,
$2^X$ is the exponential in the category, and the quantifier sends a
continuous map $p \colon X \to 2$ to~$1$ precisely when $p(x) = 1$ for
every $x \in X$. In the categories of sequential spaces, of quotients
of countably based spaces, and of compactly generated Hausdorff
spaces, we show that a space~$X$ is boolean compact if and only if
$2^X$ is discrete, and if and only if every partition of $X$ into open
sets is finite, a condition equivalent to Staum's mild countable
compactness. So boolean compactness depends only on the clopen sets of
a space, and not on which of these categories is used. It is
characterized by projections that map clopen sets to clopen sets, in
analogy with the Kuratowski--Mr\'owka theorem. For Lindel\"of totally
separated spaces, we give conditions weaker than zero dimensionality
under which boolean compactness coincides with compactness, and which
hold for the closed subspaces of finite products of Kleene--Kreisel
spaces. We also characterize the spaces~$X$ for which the
exponential~$2^X$ exists in the category of all topological spaces, by
a condition that reduces to local compactness for zero dimensional
spaces. When the exponential exists, boolean compactness says that
every open cover has a finite subfamily whose union meets every
nonempty clopen set, which for zero dimensional spaces amounts to
compactness. Our motivation comes from the theory of computation and
constructive mathematics, and we outline how, in Johnstone's
topological topos, boolean compactness characterizes the types for
which it is decidable whether a decidable property of their elements
holds everywhere.
\end{abstract}

\section{Introduction}

Let $\Cat$ be a cartesian closed category of topological
spaces~\cite{brown1964,steenrod1967,escardo-lawson-simpson2004}
containing the two-point discrete space~$2$. For a space~$X$ in
$\Cat$, let $A_X \colon 2^X \to 2$ send $p$ to $1$ exactly when
$p(x) = 1$ for every $x \in X$. The space~$X$ is \emph{boolean
  compact} if $A_X$ is continuous, where the exponential $2^X$ is
calculated in~$\Cat$. The notion is modelled on a characterization of
compactness in which the Sierpi\'nski space~$\Sierp$ takes the place
of~$2$, and its isolated point that of~$1$: when the exponential
$\Sierp^X$ exists in the category of all topological spaces, the
space~$X$ is compact if and only if the corresponding map
$\Sierp^X \to \Sierp$ is continuous~\cite{escardo2004,escardo2008},
\cite[Theorem~3.3]{escardo2020}. We study boolean compactness for the
category~$\Seq$ of sequential
spaces~\cite{franklin1965,escardo-lawson-simpson2004}, the
category~$\QCB$ of quotients of countably based
spaces~\cite{menni-simpson2002,battenfeld-schroeder-simpson2007} and
the category~$\CGH$ of compactly generated Hausdorff
spaces~\cite{brown1964,steenrod1967}, in each of which compact spaces
are boolean compact. We also consider boolean compactness for spaces
$X$ such that the exponential $2^X$ exists in the category of all
topological spaces.

The notion of boolean compactness is governed by a condition that does
not require exponentials and hence applies to all topological spaces.
A space is \emph{partition compact} if every partition of it into open
sets is finite, equivalently, if every continuous map from it to the
discrete space~$\N$ of natural numbers has finite image, or if every
countable cover of it by clopen sets has a finite subcover
(Lemma~\ref{partitions}). The last of these conditions is the mild
countable compactness of Staum~\cite{staum1974}, who showed it to be
equivalent to the first. In each of the three categories, a space~$X$
is boolean compact if and only if it is partition compact, and if and
only if $2^X$ is discrete (Theorem~\ref{main}). The proof rests on
cartesian closedness, on the one-point compactification $\NInf$ of
$\N$, and on the fact that the topology of every space in the category
is determined by maps from compact \emph{generating spaces}~$T$ for
which $2^T$ is discrete (Lemma~\ref{probes}), and the theorem holds
for every category with compact generating spaces
(Definition~\ref{general-setting}), a notion based on the generated
spaces of~\cite{escardo-lawson-simpson2004}. So the notion of boolean
compactness depends only on the clopen sets of a space, and it does
not depend on which of the three categories containing the space is
used. A Lindel\"of space~$X$ is boolean compact precisely when the
space~$\Z X$, whose topology is generated by the clopen sets of $X$,
is compact, and in general $X$ is boolean compact precisely when
$\Z X$ is pseudocompact (Corollary~\ref{consequences}). Since only the
clopen sets matter, every connected space in these categories, such as
the real line, is boolean compact, and the notion is informative for
the totally separated spaces, whose clopen sets separate the points.
In analogy with the Kuratowski--Mr\'owka characterization of
compactness by closed projections~\cite[p.~21]{mrowka1959},
\cite[Theorem~3.1.16]{engelking1989}, boolean compactness is
characterized by projections $X \times Y \to Y$ that map clopen sets
to clopen sets (Theorem~\ref{clopen-projections}), and a
type-theoretic counterpart of this characterization
is~\cite[Proposition~4.19]{escardo2026}.

Partition compactness is weaker than compactness, for two independent
reasons, as the following examples show: the space~$\omega_1$ (the
first uncountable ordinal, with the order topology) is zero
dimensional and not Lindel\"of, and a countable space of Gutik, Pagon
and Repov\v{s}~\cite[Example~4.9]{gutik-pagon-repovs2010} is
Lindel\"of, totally separated and not zero dimensional
(Examples~\ref{omega1} and~\ref{countable-example}). For
Lindel\"of totally separated spaces, compactness and boolean
compactness agree under conditions weaker than zero dimensionality,
which say that $X$ is obtained from $\Z X$ by the sequential
coreflection in $\Seq$ and $\QCB$, and by $k$-ification in $\CGH$
(Theorems~\ref{main-seq}, \ref{main-qcb} and~\ref{main-cgh}). In
$\Seq$, we assume in addition that $\Z X$ is sequentially compact when
it is compact, and we do not know whether this can be dropped
(Question~\ref{drop-K}). In $\QCB$, Lindel\"ofness is automatic, and
these conditions hold for the closed subspaces of finite products of
Kleene--Kreisel
spaces~\cite{kleene1959,kreisel1959,longley-normann2015}, the spaces
obtained from the discrete space~$\N$ by repeatedly forming
exponentials. Such a subspace need not be zero dimensional. For these
subspaces, compactness, countable compactness, sequential compactness,
boolean compactness and compactness of $\Z X$ are equivalent
(Theorem~\ref{kk-characterization}).

Finally, we characterize the spaces~$X$ for which the exponential
$2^X$ exists in the category $\Top$ of all
topological spaces, by a
condition that reduces to local compactness for zero dimensional
spaces, and we describe boolean compactness in $\Top$
(Theorem~\ref{top-exponential}, Corollary~\ref{top-cases} and
Proposition~\ref{top-bc}). In particular, for a zero dimensional
space, boolean compactness in $\Top$ amounts to compactness, with no
countability hypothesis. Whereas boolean compactness and partition
compactness in the categories $\Seq$, $\QCB$ and $\CGH$ agree, as
discussed above, in the category of topological spaces there is an
exponentiable space that is partition compact but not boolean compact
(Corollary~\ref{top-bc-cases}).

Our interest in boolean compactness comes from the theory of
computation and constructive mathematics, and specifically from the
notion of $\Sigma$-compact type of~\cite{escardo2026}. For such a
type, it is decidable whether a decidable property of its elements
holds everywhere. Under Smyth's dictionary between topology and
computation~\cite{smyth1983,smyth1992}, decidable properties
correspond to clopen sets, and boolean compactness is the
corresponding topological notion. In Section~\ref{sec-discussion}, we
outline how our results read in Johnstone's topological
topos~\cite{johnstone1979}, which interprets the type theory
of~\cite{escardo2026}: a sequential space is $\Sigma$-compact as a
type precisely when it is boolean compact, the totally separated types
are precisely the totally separated sequential spaces, and a closed
subtype of a type of G\"odel's system~T is $\Sigma$-compact precisely
when the corresponding space is compact
(Theorem~\ref{kk-characterization}).

\paragraph{Contributions.} Partition compactness is equivalent to
Pierce's $Z$-pseudo\-compact\-ness~\cite{pierce1961} and to Staum's
mild countable compactness~\cite{staum1974}. Both papers prove the
notion that they introduce equivalent to partition compactness, but
state this condition without giving it a name. The two examples above
use spaces from the literature (Section~\ref{examples}). To our
knowledge, the following are new.
\begin{enumerate}
\item The identification, in the three categories, of the spaces whose
  quantifier $2^X \to 2$ is continuous as the partition compact
  spaces, together with the discreteness of~$2^X$
  (Theorem~\ref{main}).
\item The characterization of these spaces by clopen projections
  (Theorem~\ref{clopen-projections}).
\item The agreement of boolean compactness with compactness under two
  conditions that originate in~\mbox{\cite{escardo2008}
  }\hskip0pt(Theorems~\ref{main-seq}, \ref{main-qcb}
  and~\ref{main-cgh}), with a proof for the closed subspaces of
  finite products of Kleene--Kreisel spaces that works directly with
  the spaces, where~\cite{escardo2008} works with domains
  (Theorem~\ref{kk-characterization}).
\item The characterization of the spaces~$X$ for which $2^X$ exists in
  $\Top$ (Theorem~\ref{top-exponential}), with the divergence between
  $\Top$ and the categories $\Seq$ and~$\CGH$ that $\omega_1$ exhibits
  (Corollary~\ref{top-bc-cases}).
\end{enumerate}

\paragraph{Organization.} Section~\ref{sec-prelims} recalls the notion
of total separatedness, the construction of the zero dimensional
reflection and the three categories discussed above.
Section~\ref{sec-notions} introduces partition compactness and boolean
compactness, shows that they coincide in the mentioned categories, and
characterizes them by clopen projections. Section~\ref{sec-agree}
gives conditions under which boolean compactness agrees with
compactness, and shows that these hold for the closed subspaces of
finite products of Kleene--Kreisel spaces.  Section~\ref{sec-top}
characterizes the spaces for which $2^X$ exists in $\Top$, and
describes boolean compactness there.  Section~\ref{sec-discussion}
discusses the computational motivation of this work and outlines
further directions.

\section{Preliminaries}\label{sec-prelims}

We first recall totally separated and zero dimensional spaces, then
the cartesian closed categories of generated
spaces~\cite{escardo-lawson-simpson2004}, then introduce the
cartesian closed categories with compact generating spaces, and
finally recall the sequential spaces~\cite{franklin1965} and the QCB
spaces~\cite{menni-simpson2002,battenfeld-schroeder-simpson2007}, and
the compactly generated Hausdorff
spaces~\cite{brown1964,steenrod1967}.

\subsection{Totally separated and zero dimensional spaces}

Recall that a \emph{clopen}
set is a set that is both closed and open.
A space~$X$ is \emph{totally separated}
if for any two distinct
points~$x$ and $y$ there is a clopen set containing $x$ and not $y$,
and \emph{zero dimensional}
if its clopen sets form a base. Totally
separated spaces are also called totally disconnected, a name used as
well for the weaker condition that the connected components are
singletons, so we follow~\cite{johnstone1982} in saying totally
separated. We write $\Clopen(X)$
for the set of clopen subsets of $X$,
and $\Z X$
for the set~$X$ with the topology generated by
$\Clopen(X)$, as in~\cite{escardo2008}. This space is called the
ultraregular kernel of~$X$ in~\cite{staum1974}. Since $\Clopen(X)$ is
closed under finite intersections, it is a base of~$\Z X$. The
space~$\Z X$ is coarser than $X$ and has the same clopen sets as $X$,
it is Hausdorff precisely when $X$ is totally separated, and it
coincides with $X$ exactly when $X$ is zero
dimensional~\cite[Theorem~4]{staum1974}. The identity map
$X \to \Z X$ is the reflection of $X$ into the zero dimensional
spaces: $\Z X$ is zero dimensional, and a continuous map from $X$ to a
zero dimensional space~$Y$ is continuous from $\Z X$ to $Y$, because
the preimages of the clopen subsets of $Y$, which form a base of $Y$,
are clopen in~$X$.

\subsection{Cartesian closed categories of generated
spaces}\label{subsec-generated}

Let $\Gen$ be a class of spaces, called generating spaces.
Following~\cite[Definition~3.1]{escardo-lawson-simpson2004}, a
\emph{probe}
of a space~$Z$ is a continuous map $T \to Z$ from a
generating space~$T$, and we write $\Gen Z$ for the space~$Z$
retopologized with the final topology of its probes, which is finer
than that of~$Z$. The space~$Z$ is
\emph{$\Gen$-generated}
if
$\Gen Z = Z$. We write
$\Top_\Gen$ for the full subcategory of $\Top$
consisting of the $\Gen$-generated spaces.

The class~$\Gen$ is \emph{productive}
if every generating space is
exponentiable in $\Top$ and the topological product of any two
generating spaces is
$\Gen$-generated~\cite[Definition~3.5]{escardo-lawson-simpson2004}.
Locally compact Hausdorff spaces, and in particular compact Hausdorff
spaces, are exponentiable
in~$\Top$~\cite[Section~2]{escardo-lawson-simpson2004}. If $\Gen$ is
productive, then $\Top_\Gen$ is cartesian
closed~\cite[Theorem~3.6]{escardo-lawson-simpson2004}, and the product
in $\Top_\Gen$ of two spaces $X$ and $Y$ is
$\Gen(X \times Y)$~\cite[Section~5]{escardo-lawson-simpson2004}, the
set $X \times Y$ with the usual projections and a topology finer than
the product topology. If moreover $Y$ is exponentiable in $\Top$, then
the topological product $X \times Y$ is itself
$\Gen$-generated~\cite[Theorem~5.4(ii)]{escardo-lawson-simpson2004},
and so it is the product in~$\Top_\Gen$.

Discrete spaces, such as the one-point space~$1$ and the space~$2$,
are $\Gen$-generated, and the points of a space~$Z$ in $\Top_\Gen$
correspond to the morphisms $1 \to Z$. Hence, when $\Gen$ is
productive, the exponential~$Y^X$ can be taken to be the set of
continuous maps $X \to Y$, with the evaluation map
$(g,x) \mapsto g(x)$. A morphism $f \colon X' \to X$ induces a
morphism $Y^X \to Y^{X'}$ sending $g$ to $g \circ f$, and a morphism
$h \colon Y \to Y'$ induces a morphism $Y^X \to Y'^X$ sending $g$ to
$h \circ g$. For $x \in X$, evaluation at $x$ is a morphism
$\ev_x \colon Y^X \to Y$, being the composite of $g \mapsto (g,x)$
with the evaluation~map.

We identify a continuous map $p \colon X \to 2$ with the clopen
set~$p^{-1}(1)$, so that $2^X$ is the set~$\Clopen(X)$ with a
topology. The points of $2^X$ are closed, since $\{p\}$ is the
intersection of the closed sets~$\ev_x^{-1}(p(x))$.

\subsection{Cartesian closed categories with compact generating
spaces}

We write $\NInf= \N \cup \{\infty\}$
for the one-point
compactification of the discrete space~$\N$, in which a set containing
$\infty$ is open precisely when it contains all but finitely many
elements of~$\N$. It is compact, Hausdorff, zero dimensional,
countably based and exponentiable in~$\Top$. A map
$u \colon \NInf\to Z$ into a space~$Z$ is continuous exactly when
$u(n) \to u(\infty)$.

\begin{definition}\label{general-setting}
A full subcategory~$\Cat$ of $\Top$ is a
\emph{category with compact generating
spaces}
if it comes
with a productive class~$\Gen$ of compact spaces, called its
\emph{generating spaces}, such that the spaces of $\Cat$ are
$\Gen$-generated, $\Cat$ contains the generating spaces and the spaces
$1$, $2$ and~$\NInf$, and $\Cat$ is closed under the finite products
and exponentials of~$\Top_\Gen$.
\end{definition}

Such a category~$\Cat$ is cartesian closed, with the products and
exponentials of~$\Top_\Gen$ described in
Section~\ref{subsec-generated}. Examples are the categories $\Seq$,
$\QCB$ and~$\CGH$ (Sections~\ref{subsec-seq}
and~\ref{subsec-cgh}). In the rest of this subsection, $\Cat$ is a
category with compact generating spaces~$\Gen$.

\begin{lemma}\label{probes}
\begin{enumerate}
\item[(a)] A subset~$U$ of a space~$Z$ in $\Cat$ is open if
$u^{-1}(U)$ is open for every probe $u \colon T \to Z$.
\item[(b)] The product in $\Cat$ of a space in $\Cat$ and a generating
space is their product in~$\Top$.
\item[(c)] For every generating space~$T$ and every discrete space~$D$
in~$\Cat$, the exponential~$D^T$ is discrete.
\end{enumerate}
\end{lemma}

\begin{proof}
(a) This is the definition of a $\Gen$-generated space.

(b) Let $X$ be a space in $\Cat$ and $T$ a generating space. Since $T$
is exponentiable in $\Top$, the topological product $X \times T$ is
$\Gen$-generated, and so it is their product in $\Top_\Gen$
(Section~\ref{subsec-generated}), and hence in~$\Cat$.

(c) Let $v \colon T' \to D^T$ be a probe, and let $f \colon T'
\times T \to D$ be the morphism with $f(s,t) = v(s)(t)$, which is
continuous for the product topology by (b). Let $s \in T'$.
Each $t \in T$ has an open neighbourhood~$M_t$, and $s$ an open
neighbourhood~$N_t$, such that $f$ is constant on $N_t \times M_t$.
Finitely many sets $M_{t_1}, \ldots, M_{t_n}$ cover the compact
space~$T$, and for $s'$ in $N = N_{t_1} \cap \cdots \cap N_{t_n}$ and
$t \in M_{t_i}$ we have $f(s',t) = f(s,t)$. So $v$ is constant on the
neighbourhood~$N$ of $s$, the fibers of $v$ are open, and $v^{-1}(U)$
is open for every $U \subseteq D^T$. By (a), every subset of $D^T$ is
open.
\end{proof}

\subsection{Sequential spaces and QCB spaces}\label{subsec-seq}

A subset~$U$ of a space~$Z$ is
\emph{sequentially open}
if every
sequence converging to a point of $U$ is eventually in $U$, and $Z$ is
\emph{sequential}
if its sequentially open subsets are open. First
countable spaces are sequential~\cite[Theorem~1.6.14]{engelking1989}:
if $U$ is sequentially open and $x \in U$ has a decreasing
neighbourhood base $V_1 \supseteq V_2 \supseteq \cdots$, then some
$V_n$ lies in $U$, for otherwise points $x_n \in V_n \setminus U$
would converge to~$x$.

The first equivalence in part~(b) of the following lemma can be found
in~\cite[Proposition~1.6.15]{engelking1989}, and the construction is
the case of~\cite[Definition~3.1 and
Corollary~3.4]{escardo-lawson-simpson2004} in which the maps
considered are those from~$\NInf$.

\begin{lemma}\label{coreflection}
For a space~$Z$, its
\emph{sequential coreflection}~$SZ$ is the
space~$Z$ retopologized with its sequentially open subsets as the
open sets.
\begin{enumerate}
\item[(a)] $SZ$ is a topological space finer than $Z$, with the same
convergent sequences and the same limits as $Z$, and it is sequential.
\item[(b)] For a sequential space~$W$, a map $f \colon W \to Z$ is
continuous if and only if it preserves convergent sequences, if and
only if $f \colon W \to SZ$ is continuous.
\end{enumerate}
\end{lemma}

\begin{proof}
(a) Sequentially open sets are closed under arbitrary unions and
finite intersections, and open sets are sequentially open, so $SZ$ has
a topology finer than that of~$Z$. Convergence in $SZ$ therefore
implies convergence in $Z$ to the same limit. Conversely, if
$x_n \to x$ in $Z$ and $U$ is open in $SZ$ with $x \in U$, then $U$ is
sequentially open in $Z$, so $x_n \in U$ for all large~$n$. Hence the
sequentially open subsets of $SZ$ are those of $Z$, which are the open
sets of~$SZ$.

(b) Continuous maps preserve convergent sequences. If $f$ preserves
convergent sequences, then the preimage of a sequentially open subset
of $Z$ is sequentially open in $W$, hence open. This applies to the
open subsets of $Z$, which are sequentially open, and to the open
subsets of~$SZ$.
\end{proof}

We write $\Seq$ for the category of sequential
spaces and continuous
maps. A \emph{QCB space}
is a topological quotient of a countably
based space. QCB spaces are sequential, because countably based spaces
are first countable and a quotient of a sequential space is
sequential~\cite[Proposition~1.2]{franklin1965}. We write
$\QCB$ for
the full subcategory of $\Seq$ consisting of the QCB spaces. Both
categories are cartesian
closed~\cite{menni-simpson2002,escardo-lawson-simpson2004}.

The finite products of copies of~$\NInf$ are compact Hausdorff spaces,
hence exponentiable in~$\Top$, and they are closed under finite
products, so they form a productive class~$\Gen$ of compact spaces.
The sequential spaces are the $\Gen$-generated spaces, as can be found
in~\cite[Proposition~1.1]{franklin1965}, where $\NInf$ is written as
$\omega+1$, and in~\cite[Corollary~3.4]{escardo-lawson-simpson2004},
so that $\Seq$ is~$\Top_\Gen$. The category~$\QCB$ is closed in $\Seq$
under countable limits and
exponentials~\cite[Corollary~7.3]{escardo-lawson-simpson2004}. Both
categories contain the countably based spaces, among them the
space~$2$ and the generating spaces. So $\Seq$ and $\QCB$ are
categories with compact generating spaces, namely the finite products
of copies of~$\NInf$.

In $\Seq$ and $\QCB$, a sequence~$(z_n,w_n)$ converges to $(z,w)$ in a
product $Z \times W$ if and only if $z_n \to z$ and $w_n \to w$. This
holds in the category of limit spaces, recalled in
Section~\ref{subsec-topos} below, and the embedding of $\Seq$ into it
preserves finite products and exponentials (see
e.g.~\cite[Section~3]{menni-simpson2002}), as does the inclusion of
$\QCB$ into~$\Seq$~\cite[Corollary~7.3]{escardo-lawson-simpson2004}.

The condition in the following lemma is known as continuous
convergence, and the exponentials of limit spaces are described by it
(see e.g.~\cite[Section~3]{menni-simpson2002}), so the lemma holds for
the same reasons.

\begin{lemma}\label{conv-exp}
Let $\Cat$ be $\Seq$ or $\QCB$, and let $X$ and $Y$ be spaces
in~$\Cat$. A sequence~$(p_n)$ converges to $p$ in $Y^X$ if and only if
$p_n(x_n) \to p(x)$ for every convergent sequence $x_n \to x$ in~$X$.
\end{lemma}

\subsection{Compactly generated Hausdorff spaces}\label{subsec-cgh}

A space~$Z$ is
\emph{compactly generated}, or a \emph{$k$-space}, if
every subset~$U$ of $Z$ such that $U \cap C$ is open in $C$ for every
compact $C \subseteq Z$ is open. For a Hausdorff space~$Z$, its
\emph{$k$-ification}~$kZ$ is the space~$Z$ retopologized in this way.
We use the following standard facts~\cite{brown1964,steenrod1967}. The
space~$kZ$ is a Hausdorff $k$-space, finer than $Z$, with the same
compact subsets as $Z$, on which the two topologies agree. The full
subcategory~$\CGH$ of $\Top$ consisting of the
Hausdorff $k$-spaces is
cartesian closed. The product of $X$ and $Y$ is $k(X \times Y)$, and
the exponential~$Y^X$ is the set of continuous maps $X \to Y$ with the
$k$-ification of the
\emph{compact-open topology}, whose subbasic open
sets are the sets $\{f : f(C) \subseteq U\}$ with $C \subseteq X$
compact and $U \subseteq Y$ open. Compact Hausdorff spaces are
$k$-spaces, and so are Hausdorff sequential
spaces~\cite[Theorem~3.3.20]{engelking1989}, because a convergent
sequence together with its limit is compact.

The compact Hausdorff spaces form a productive class~$\Gen$ of compact
spaces, since they are exponentiable in~$\Top$ and closed under finite
products. A Hausdorff space is $\Gen$-generated if and only if it is a
$k$-space~\cite[Remark~4.4]{escardo-lawson-simpson2004}, and the
product and the exponential of $\CGH$ described above are those
of~$\Top_\Gen$~\cite[Remarks~4.4 and~5.20, and
Proposition~5.21]{escardo-lawson-simpson2004}. So $\CGH$, which
contains the compact Hausdorff spaces, $2$ and~$\NInf$, is a category
with compact generating spaces, namely the compact Hausdorff spaces.

\section{Notions of compactness}\label{sec-notions}

We first recall the standard notions of compactness, then recall mild
compactness~\cite{staum1974}, introduce partition compactness and give
two examples of partition compact spaces that are not compact, and
characterize partition compactness by clopen projections. We then
define boolean compactness and characterize it by clopen projections
as well. In the last two subsections, $\Cat$ is a category with
compact generating spaces (Definition~\ref{general-setting}), such as
$\Seq$, $\QCB$ and~$\CGH$.

\subsection{Standard notions of compactness}

A space is \emph{compact}
if every open cover has a finite subcover,
\emph{almost compact}
if every open cover has a finite subfamily whose
union is dense,
\emph{countably compact}
if every countable open cover
has a finite subcover,
\emph{Lindel\"of}
if every open cover has a
countable subcover, and
\emph{sequentially compact}
if every sequence
has a convergent subsequence. A space is
\emph{pseudocompact}
if every
continuous map from it to the real line~$\R$ is bounded. No
separation axiom is included in these definitions. For Hausdorff
spaces, almost compactness is the classical condition of
$H$-closedness~\cite[Problem~3.12.5(a)]{engelking1989}, recalled in
Section~\ref{examples} below.

\begin{lemma}\label{seq-cc}
\leavevmode
\begin{enumerate}
\item[(a)] A sequentially compact space is countably compact.
\item[(b)] A countably compact sequential Hausdorff space is
sequentially compact.
\end{enumerate}
\end{lemma}

\begin{proof}
(a) For Hausdorff spaces this
is~\cite[Theorem~3.10.30]{engelking1989}. In general, if $(U_n)$ were
a countable open cover with no finite subcover, points
$x_n \notin U_1 \cup \cdots \cup U_n$ would have a subsequence
converging to a point of some $U_m$, although only finitely many of
its terms lie in~$U_m$.

(b) This is~\cite[Proposition~1.10]{franklin1965}
and~\cite[Theorem~3.10.31]{engelking1989}.
\end{proof}

\subsection{Mild compactness and partition compactness}

The two notions of mild compactness of the following definition are
due to Staum~\cite{staum1974}, who showed that mild countable
compactness is equivalent to the condition that we call partition
compactness~\cite[Lemma~3]{staum1974}. This is the equivalence of (a)
and (d) in Lemma~\ref{partitions} below. The notion itself goes back
to Pierce~\cite{pierce1961}, who calls a space
\emph{$Z$-pseudocompact}
if every continuous integer-valued function
on it is bounded, and shows that this fails exactly when the space has
an infinite partition into countably many open sets, and exactly when
it has a continuous map onto the discrete space of positive
integers~\cite[Definition~1.8.1 and Lemma~1.8.2]{pierce1961}. This is
the equivalence of (a) and (c) in Lemma~\ref{partitions}, for
countable partitions. Pierce also observes that pseudocompact spaces
and connected spaces have this property. To make the paper
self-contained, we include a proof of Lemma~\ref{partitions}, which
follows those of~\cite[Lemma~3]{staum1974}
and~\cite[Lemma~1.8.2]{pierce1961}.

\begin{definition}\label{pc-def}
A space~$X$ is \emph{mildly compact}
if every cover of $X$ by clopen
sets has a finite subcover,
\emph{mildly countably compact}
if every
countable cover of $X$ by clopen sets has a finite subcover, and
\emph{partition compact}
if every partition of $X$ into open sets is
finite.
\end{definition}

The members of a partition are understood to be nonempty. Those of a
partition into open sets are clopen, since the complement of each is
the union of the others. Because the clopen sets of $X$ form a base
of~$\Z X$, the space~$X$ is mildly compact if and only if $\Z X$ is
compact, so that a zero dimensional space is mildly compact if and
only if it is compact~\cite[Theorem~2]{staum1974}.

\begin{lemma}\label{partitions}
For every space~$X$ the following are equivalent.
\begin{enumerate}
\item[(a)] $X$ is partition compact.
\item[(b)] Every continuous map from $X$ to a discrete space has
finite image.
\item[(c)] Every continuous map from $X$ to $\N$ has finite image.
\item[(d)] $X$ is mildly countably compact.
\item[(e)] Every decreasing sequence of nonempty clopen subsets of $X$
has nonempty intersection.
\end{enumerate}
\end{lemma}

\begin{proof}
(a) implies (b), because the nonempty fibers of a continuous map into
a discrete space form a partition of $X$ into open sets, and (b)
implies (c) because $\N$ is discrete. To show that (c) implies (d),
let $D_1, D_2, \ldots$ be clopen sets covering~$X$. The map $x \mapsto
\min\{n : x \in D_n\}$ is continuous, since its fibers $D_n \setminus
(D_1 \cup \cdots \cup D_{n-1})$ are clopen, so its image is finite by
(c), bounded by some~$N$, and then $D_1, \ldots, D_N$ cover~$X$. To
show that (d) implies (a), assume the negation of (a). Then $X$ has an
infinite partition into clopen sets. Choose distinct members $P_1,
P_2, \ldots$ of it and let $R$ be the union of the others. Then $R$ is
open, and it is closed because its complement $\bigcup_n P_n$ is open,
so $P_1, P_2, \ldots$ and $R$ form a countable clopen cover with no
finite subcover, which establishes the negation of (d). Finally, (d)
and (e) are equivalent by taking complements, once a countable clopen
cover is replaced by the increasing sequence of its finite unions.
\end{proof}

Every pseudocompact space is partition compact, by
Lemma~\ref{partitions}(c), since a continuous map to $\N$ is a
continuous map to $\R$, and a bounded subset of $\N$ is finite.
Countably compact spaces and mildly compact spaces, and in particular
compact spaces, are mildly countably compact, and hence partition
compact by Lemma~\ref{partitions}(d). So are connected spaces, such as
$\R$, which is not pseudocompact.

The following corollary relates the partition compactness of~$X$ to
properties of~$\Z X$. The last statement of part~(a)
is~\cite[Theorem~4]{staum1974}.

\begin{corollary}\label{pc-consequences}
Let $X$ be a space.
\begin{enumerate}
\item[(a)] If two topologies on the same set have the same clopen
sets, then one is partition compact if and only if the other~is. In
particular, $X$ is partition compact if and only if $\Z X$~is.
\item[(b)] If $X$ is Lindel\"of, then $X$ is partition compact if and
only if it is mildly compact, that is, if and only if $\Z X$ is
compact.
\end{enumerate}
\end{corollary}

\begin{proof}
(a) A map to the discrete space~$\N$ is continuous precisely when its
fibers are clopen, so this follows from Lemma~\ref{partitions}(c). (b)
If $X$ is Lindel\"of, then every cover of $X$ by clopen sets has a
countable subcover, so $X$ is mildly compact if and only if it is
mildly countably compact, which is partition compactness by
Lemma~\ref{partitions}(d). And $X$ is mildly compact if and only if
$\Z X$ is compact, as observed after Definition~\ref{pc-def}.
\end{proof}

The following lemma is due to Pierce. Its second statement
is~\cite[Lemma~1.9.3]{pierce1961}, and its first statement
is~\cite[Corollary~1.9.4]{pierce1961}, where the Hausdorff quotient
of~$\Z X$, which identifies the points that have the same clopen
neighbourhoods, stands in place of~$\Z X$. To make the paper
self-contained, we include a proof, which follows that
of~\cite[Lemma~1.9.3]{pierce1961} and works in~$\Z X$ directly, so
that it gives the two statements together.

\begin{lemma}[Pierce~\cite{pierce1961}]\label{pierce-lemma}
A space~$X$ is partition compact if and only if $\Z X$ is
pseudocompact. In particular, a zero dimensional space is partition
compact if and only if it is pseudocompact.
\end{lemma}

\begin{proof}
 A continuous map $X \to \N$ has clopen fibers, so it is continuous
on~$\Z X$, and it is bounded if $\Z X$ is pseudocompact, so that $X$
is then partition compact by Lemma~\ref{partitions}(c). Conversely,
let $X$ be partition compact, and suppose that $f \colon \Z X \to \R$
is continuous and unbounded. Choose points~$x_n$ and real
numbers~$r_n$ tending to infinity with
$r_1 < |f(x_1)| < r_2 < |f(x_2)| < \cdots$, and, since the clopen sets
of $X$ form a base of~$\Z X$, choose a clopen set~$V_n$ of $X$ with
$x_n \in V_n \subseteq {}$ $\{x : r_n < |f(x)| < r_{n+1}\}$. The
sets~$V_n$ are nonempty and pairwise disjoint. Let $V_0$ be the
complement of their union. It is the union over~$n$ of the sets
$\{x : |f(x)| < r_{n+1}\} \setminus (V_1 \cup \cdots \cup V_n)$, which
are open in~$\Z X$. Indeed, every point~$x$ of~$V_0$ lies in one of
these sets, because $|f(x)| < r_{n+1}$ for some~$n$, and a point of
the $n$th of these sets lies outside $V_m$ for $m \leq n$ by
construction, and for $m > n$ because $|f|$ exceeds $r_m \geq r_{n+1}$
on~$V_m$. So $V_0$ is open in~$\Z X$, and hence in~$X$, and the
sets~$V_n$, together with $V_0$ if it is nonempty, form an infinite
partition of $X$ into open sets, which contradicts partition
compactness.
\end{proof}

\subsection{Examples of partition compact spaces that are not
  compact} \label{examples}

Compact spaces are mildly compact, and mildly compact spaces are
partition compact. Neither implication can be reversed, for two
separate reasons: mild compactness concerns covers by clopen sets
rather than by open sets, and partition compactness, in the form of
Lemma~\ref{partitions}(d), concerns countable covers by clopen sets
rather than arbitrary ones. The following two examples show that each
reason occurs on its own. The first is a zero dimensional space that
is partition compact and not mildly compact, and the second is a
Lindel\"of totally separated space that is mildly compact and not
compact. Total separatedness is the point of the second example. A
connected Lindel\"of space that is not compact, such as the real line,
is mildly compact because its only clopen sets are the empty set and
the whole space, and Staum~\cite[p.~171]{staum1974} gives the
interval~$[0,1]$ with the points $1, 1/2, 1/3, \ldots$ deleted. In the
second example, the clopen sets separate the points, and still they
fall short of forming a base.

The space of the following example is the space~$W_0$
of~\cite[Example~3.1.27]{engelking1989}, which introduces the base of
the segments $(\alpha,\beta]$ together with $\{0\}$, proves that the
space~$W$ of ordinals at most~$\omega_1$ is compact, and records that
$W$ is Hausdorff and that $W_0$ is first countable. That $W_0$ is
countably compact and not compact is proved
in~\cite[Example~3.10.16]{engelking1989}. The space~$W_0$ is given
in~\cite{staum1974}, and attributed there
to~\cite{gillman-jerison1960}, as an example of a mildly countably
compact space that is not mildly compact.

\begin{example}\label{omega1}
The space~$\omega_1$ of countable ordinals, with the order topology,
is first countable, Hausdorff and zero dimensional, and it is
partition compact but not mildly compact, and hence neither compact
nor Lindel\"of. \noqed
\end{example}

\begin{proof}
The intervals $(\alpha,\beta] = [\alpha+1,\beta+1)$, together with
$\{0\}$, form a base of clopen sets, since the complement
$[0,\alpha+1) \cup (\beta,\omega_1)$ of $(\alpha,\beta]$ is open. They
separate points, so $\omega_1$ is zero dimensional and Hausdorff. It
is first countable: $0$ and the successor ordinals are isolated, and a
limit ordinal~$\lambda$ has the neighbourhood base of the
intervals~$(\alpha_n,\lambda]$, where $(\alpha_n)$ is an increasing
sequence with supremum $\lambda$, which exists because a countable
limit ordinal has cofinality~$\omega$.

Every sequence~$(x_n)$ in $\omega_1$ has a convergent subsequence.
Infinitely many indices~$n$ satisfy $x_m \geq x_n$ for all $m > n$,
for otherwise from some index on every term would be followed by a
smaller one, producing an infinite strictly decreasing sequence of
ordinals. These indices give a non-decreasing subsequence, which
converges to its supremum, a countable ordinal. So $\omega_1$ is
sequentially compact, hence countably compact, hence partition
compact.

The clopen sets~$[0,\alpha]$, for $\alpha < \omega_1$,
cover~$\omega_1$, and the union of finitely many of them is
$[0,\alpha]$ for the largest $\alpha$ occurring, which is
not~$\omega_1$. So $\omega_1$ is not mildly compact, and hence not
compact. It is not Lindel\"of either, because a Lindel\"of partition
compact space is mildly compact, by
Corollary~\ref{pc-consequences}(b).
\end{proof}

The following space is the underlying topological space
of~\cite[Example~4.9]{gutik-pagon-repovs2010}, where it is observed
to be Hausdorff, nonregular and $H$-closed. A Hausdorff space is
\emph{$H$-closed}
if it is closed in every Hausdorff space that
contains it, and this amounts to almost
compactness~\cite[Problem~3.12.5(a)]{engelking1989}. We use the same
topology, without the additional partial order considered there.
The properties needed here are verified below.

\begin{example}\label{countable-example}
Let $Y = \{0\} \cup \{1/n : n \geq 1\}$ with its usual topology,
and let $X$ consist of the set $\N_{\geq 1} \times Y$ and a further
point~$\alpha$. At the points of $\N_{\geq 1} \times Y$ take the
product topology, with $\N_{\geq 1}$ discrete, and at~$\alpha$ take
the neighbourhood base
\[
  U_k = \{\alpha\} \cup
  \bigl(\{k,k+1,\ldots\} \times (Y \setminus \{0\})\bigr)
  \qquad (k \geq 1).
\]
Then $X$ is countable, Hausdorff, countably based, Lindel\"of and
totally separated, its zero dimensional reflection~$\Z X$ is
homeomorphic to the ordinal~$\omega^2+1$, and it is almost compact
and mildly compact, hence partition compact, and not countably
compact. In particular, $X$ is not zero dimensional. \noqed
\end{example}

\begin{proof}
Write $B_i = \{i\} \times Y$, and let $K$ be the same set with the
same topology away from~$\alpha$, but with neighbourhood base
\[
  V_k = \{\alpha\} \cup \bigcup_{i \geq k} B_i
\]
at~$\alpha$. This is a sequence of convergent sequences with their
limits and a final limit point, homeomorphic to~$\omega^2+1$. It is
compact, Hausdorff and zero dimensional. Its topology is coarser
than that of~$X$, so $X$ is Hausdorff and totally separated. The
singletons $\{(i,1/n)\}$, the sets
$\{(i,0)\} \cup \{(i,1/n) : n \geq m\}$ and the sets~$U_k$
form a countable base of~$X$. The space is countable and hence
Lindel\"of.

Every clopen subset of $K$ is clopen in~$X$. Conversely, let $C$ be
clopen in $X$ and contain~$\alpha$. It contains some~$U_k$. For
$i \geq k$, the points $(i,1/n)$ belong to $C$ and converge to
$(i,0)$ in~$X$, so $(i,0) \in C$, since $C$ is closed. Thus
$V_k \subseteq C$. Away from~$\alpha$ the two topologies agree, so
both $C$ and its complement are open in~$K$. If $\alpha \notin C$,
apply the same argument to its complement. Hence $X$ and $K$ have
the same clopen sets, and $\Z X = K$. The compactness of $K$ gives
mild compactness, and hence partition compactness, of~$X$.

To see that $X$ is almost compact, let $\mathcal{U}$ be an open
cover and choose $U \in \mathcal{U}$ containing~$\alpha$. There is
a $k$ with $U_k \subseteq U$. Each $B_i$ is compact, so finitely
many members of the cover cover $B_1 \cup \cdots \cup B_{k-1}$.
Together with $U$ they have dense union, since the closure of~$U_k$
contains~$V_k$.

The set $D = \{(i,0) : i \geq 1\}$ is closed and discrete in~$X$.
The sets $U_1$ and $B_i$, for $i \geq 1$, form a countable open
cover with no finite subcover, since a finite subfamily covers only
finitely many points of~$D$. So $X$ is not countably compact. If it
were zero dimensional, it would coincide with the compact space
$\Z X$.
\end{proof}

By Corollary~\ref{pc-consequences}(b), for a Lindel\"of space~$X$,
partition compactness implies compactness exactly when compactness of
$\Z X$ implies that of~$X$. Example~\ref{countable-example} shows that
this can fail, and Example~\ref{omega1} shows that without a
countability hypothesis such as Lindel\"ofness the two properties can
disagree even for zero dimensional spaces.

\subsection{Partition compactness and clopen
projections}

A theorem of Kuratowski and Mr\'owka~\cite[p.~21]{mrowka1959} says
that a space~$X$ is compact if and only if the projection
$X \times Y \to Y$ is a closed map for every space~$Y$ (see
also~\cite[Theorem~3.1.16]{engelking1989} for Hausdorff spaces). We
call a map $f \colon Z \to W$ \emph{clopen}
if $f(C)$ is clopen in $W$
for every clopen subset~$C$ of~$Z$. A map that is both open and closed
is clopen, and the projection $\R \times \R \to \R$ is clopen, since
$\R \times \R$ is connected, but it is not closed.

The following clopen set is used in the proofs of
Proposition~\ref{clopen-projection-top} and~Theorem~\ref{main}, in the
second case through the morphism $\NInf \to 2^X$ that corresponds to
it by cartesian closedness.

\begin{lemma}\label{W-lemma}
Let $X$ be any topological space and $f \colon X \to \N$ a
continuous~map. The set~$W_f$ of pairs $(x,m)$ in $X \times \NInf$
with $m = \infty$ or $f(x) \leq m$ is clopen for the product topology.
\end{lemma}

\begin{proof}
It is enough to find, for each point of $X \times \NInf$, a
neighbourhood whose points are all in $W_f$ or all outside it, since
then $W_f$ and its complement are both open. A point~$(x,m)$ with $m$
finite has the neighbourhood $f^{-1}(f(x)) \times \{m\}$, whose points
are all in $W_f$ or all outside it, according to whether $f(x) \leq
m$. A point~$(x,\infty)$ has the neighbourhood
\[
  f^{-1}(f(x)) \times (\{m \in \N : m \geq f(x)\} \cup \{\infty\}),
\]
which is contained in~$W_f$.
\end{proof}

The theorem of Kuratowski and Mr\'owka has the following counterpart
for partition compactness, in which a single projection suffices.

\begin{proposition}\label{clopen-projection-top}
A topological space~$X$ is partition compact if and only if the
projection $X \times \NInf \to \NInf$ of the topological product maps
clopen sets to clopen sets.
\end{proposition}

\begin{proof}
If $X$ is not partition compact, then Lemma~\ref{partitions}(c) gives
a continuous map $f \colon X \to \N$ with infinite image, so that $f$
is unbounded, and the set~$W_f$ of Lemma~\ref{W-lemma} is clopen. Its
complement is clopen, and it projects onto the set of $m \in \N$ such
that $f(x) > m$ for some $x \in X$, which is $\N$ because $f$ is
unbounded. As $\N$ is not closed in $\NInf$, the projection does not
map this clopen set to a clopen set. Conversely, let $X$ be partition
compact, let $C$ be a clopen subset of $X \times \NInf$, and let $P$
be its projection, which is open, because the projections of a
topological product are open maps. It remains to show that $P$ is
closed. A subset of $\NInf$ that contains $\infty$ is closed, so we
may assume that $\infty \notin P$. For $n \in \N$, the set
$[n,\infty] = \{m \in \N : m \geq n\} \cup \{\infty\}$ is clopen and
compact in~$\NInf$. Let $D_n$ be the set of points $x \in X$ such that
$\{x\} \times [n,\infty]$ is disjoint from~$C$. The complement of
$D_n$ is the projection to~$X$ of the open set
$C \cap (X \times [n,\infty])$, so $D_n$ is closed. It is also open.
Indeed, let $x \in D_n$. Each $m \in [n,\infty]$ has an open
neighbourhood~$M_m$, and $x$ an open neighbourhood~$N_m$, with
$N_m \times M_m$ disjoint from~$C$, because the complement of $C$ is
open. Finitely many sets $M_{m_1}, \ldots, M_{m_k}$ cover the compact
set~$[n,\infty]$, and then the neighbourhood
$N_{m_1} \cap \cdots \cap N_{m_k}$ of~$x$ is contained in~$D_n$. So
the sets~$D_n$ are clopen. They increase with~$n$, and they cover~$X$:
for $x \in X$, the point~$(x,\infty)$ is outside~$C$, so it has a
neighbourhood $N \times [n,\infty]$ disjoint from~$C$, and then
$x \in D_n$. By Lemma~\ref{partitions}(d), finitely many of them
cover~$X$, so that $D_N = X$ for some~$N$. Hence every member of $P$
is smaller than~$N$, and $P$, being a finite subset of~$\N$, is
closed.
\end{proof}

\subsection{Boolean compactness}

In this subsection and the next, $\Cat$ is a category with compact
generating spaces (Definition~\ref{general-setting}), for instance one
of the categories $\Seq$, $\QCB$ and~$\CGH$, and exponentials are
calculated in~$\Cat$.

\begin{definition}
For a space~$X$ in $\Cat$, the universal
quantifier
$A_X \colon 2^X
\to 2$ sends $p$ to $1$ precisely when $p(x) = 1$ for every $x \in X$,
that is, when $p$ is the constant map with value~$1$, which we
write~$c_1$. The space~$X$ is
\emph{boolean compact}
if $A_X$ is
continuous.
\end{definition}

\begin{lemma}\label{c1-open}
A space~$X$ in $\Cat$ is boolean compact if and only if the
set~$\{c_1\}$ is open in~$2^X$.
\end{lemma}

\begin{proof}
As $2$ is discrete, $A_X$ is continuous precisely when
$A_X^{-1}(1) = \{c_1\}$ and $A_X^{-1}(0) = 2^X \setminus \{c_1\}$ are
open, that is, precisely when $\{c_1\}$ is clopen. Since $\{c_1\}$ is
closed (Section~\ref{subsec-generated}), this holds precisely when
$\{c_1\}$ is open.
\end{proof}

\begin{lemma}\label{homogeneous}
For a space~$X$ in $\Cat$, the exponential~$2^X$ is homogeneous: for
any $p, q \in 2^X$ there is a homeomorphism of $2^X$ taking $p$
to~$q$.
\end{lemma}

\begin{proof}
The space~$2^X$ is a group in the category~$\Cat$ under pointwise
addition modulo~$2$. Indeed, addition modulo~$2$, written
$\oplus \colon 2 \times 2 \to 2$, is continuous, and $(2 \times 2)^X$
is isomorphic to $2^X \times 2^X$, so $(p,p') \mapsto p \oplus p'$ is
a morphism $2^X \times 2^X \to 2^X$, and every element is its own
inverse, so that inversion is the identity. Translation by
$p \oplus q$ is then a homeomorphism taking $p$ to~$q$, since it is a
morphism, as the composite of $r \mapsto (r, p \oplus q)$ with
addition, and it is its own inverse.
\end{proof}

\begin{theorem}\label{main}
For a space~$X$ in $\Cat$ the following are equivalent.
\begin{enumerate}
\item[(a)] $X$ is boolean compact.
\item[(b)] The exponential~$2^X$ is discrete.
\item[(c)] $X$ is partition compact.
\end{enumerate}
\end{theorem}

\begin{proof}
(a) and (b) are equivalent: by Lemma~\ref{c1-open}, (a) holds exactly
when $\{c_1\}$ is open, which is the case if $2^X$ is discrete, and
which conversely makes every singleton open, by
Lemma~\ref{homogeneous}.

(a) implies (c). Let $f \colon X \to \N$ be continuous. The set~$W_f$
of Lemma~\ref{W-lemma} is clopen for the product topology, and hence
for the finer topology of the product in~$\Cat$. So its characteristic
map is a morphism $X \times \NInf\to 2$, which corresponds by
cartesian closedness to a morphism $g \colon \NInf\to 2^X$ sending $m$
to $\{x : f(x) \leq m\}$ and $\infty$ to~$X$. The composite $A_X \circ
g$ is continuous and takes the value~$1$ at $\infty$, so, as $\infty$
is a limit of the finite points, it takes the value~$1$ at some finite
$m$, and then $f(X) \subseteq \{n : n \leq m\}$. By
Lemma~\ref{partitions}(c), $X$ is partition compact.

(c) implies (b). Let $v \colon T \to 2^X$ be a probe, and let
$K = v(T)$, a compact subset of~$2^X$. Let $u \colon T' \to X$ be an
arbitrary probe. The morphism $2^X \to 2^{T'}$ sending $p$ to
$p \circ u$ maps~$K$ onto a compact subset of the discrete space
$2^{T'}$ (Lemma~\ref{probes}(c)), so the set $\{p \circ u : p \in K\}$
is finite. Write $x \approx y$ if $p(x) = p(y)$ for all $p \in K$. If
$E$ is an equivalence class and $e \in E$, then $u^{-1}(E)$ is the
intersection of the sets $(p \circ u)^{-1}(p(e))$ with $p \in K$, and
only finitely many different sets occur among them, since each of them
is $q^{-1}(0)$ or $q^{-1}(1)$ for one of the finitely many maps~$q$ of
the form $p \circ u$. These sets are clopen in~$T'$, being preimages
of points of the discrete space~$2$, so $u^{-1}(E)$ is clopen. As $u$
was an arbitrary probe, Lemma~\ref{probes}(a), applied to $E$ and to
its complement, shows that $E$ is clopen in~$X$. Hence the equivalence
classes form a partition of $X$ into clopen sets, which is finite by
(c), with $m$ classes~say. Every $p \in K$ is constant on each class,
so $K$ has at most $2^m$ elements. Now let $U \subseteq 2^X$. Since
$K$ is finite, $v$ has finitely many nonempty fibers, and they are
closed, because the points of $2^X$ are closed
(Section~\ref{subsec-generated}), and since they partition~$T$, they
are also open. Hence $v^{-1}(U)$, a union of such fibers, is open. As
$v$ was an arbitrary probe, $U$ is open by Lemma~\ref{probes}(a), so
$2^X$ is discrete.
\end{proof}

The space~$\NInf$ enters the proof that (a) implies~(c), and the
generating spaces enter the proof that (c) implies~(b). The
space~$\NInf$ cannot be omitted from Definition~\ref{general-setting}.
Indeed, the one-point space alone forms a productive class of compact
spaces, the spaces that it generates are the discrete
spaces~\cite[Section~3]{escardo-lawson-simpson2004}, and the category
of discrete spaces, whose exponentials are all discrete, satisfies all
the conditions of the definition other than containing~$\NInf$. So
every discrete space satisfies conditions (a) and~(b) of
Theorem~\ref{main} in that category, whereas only the finite ones are
partition compact.

In $\CGH$, where the generating spaces are arbitrary compact Hausdorff
spaces, an infinite compact subset of an exponential~$2^X$ need not
contain a nontrivial convergent sequence, which is why the proof that
(c) implies~(b) works with partitions of~$X$ rather than with
sequences in~$2^X$. For example, let $D$ be a discrete space of
cardinality~$2^{\aleph_0}$. Its compact subsets are finite, so the
compact-open topology on the set of subsets of $D$ is the product
topology, which is compact Hausdorff, and this is the space~$2^D$
of~$\CGH$. It contains a copy of the Stone--\v{C}ech
compactification~$\beta\N$, because sending a point of $\beta\N$ to
the set of its clopen neighbourhoods embeds $\beta\N$ in the product
space of subsets of $\Clopen(\beta\N)$, a set of
cardinality~$2^{\aleph_0}$. And $\beta\N$ contains no nontrivial
convergent sequence~\cite[Corollary~3.6.15]{engelking1989}.

\begin{corollary}\label{consequences}
Let $X$ be a space in~$\Cat$.
\begin{enumerate}
\item[(a)] If $X$ is pseudocompact, in particular if $X$ is
sequentially compact, countably compact or compact, then $X$ is
boolean compact.
\item[(b)] Whether $X$ is boolean compact depends only on the
set~$\Clopen(X)$: if two topologies on the same set make it a space in
$\Seq$, $\QCB$ or $\CGH$ and have the same clopen sets, then one is
boolean compact if and only if the other~is. In particular, if $X$ is
in two of the three categories, then it is boolean compact in one of
them if and only if it is boolean compact in the other.
\item[(c)] If $X$ is Lindel\"of, then $X$ is boolean compact if and
only if $\Z X$ is compact.
\item[(d)] $X$ is boolean compact if and only if $\Z X$ is
pseudocompact.
\end{enumerate}
\end{corollary}

\begin{proof}
By Theorem~\ref{main}, boolean compactness is partition compactness.
So (a) follows from the remarks after Lemma~\ref{partitions}, since
sequentially compact spaces are countably compact, by
Lemma~\ref{seq-cc}(a), and (b) and (c) follow from parts (a) and (b)
of Corollary~\ref{pc-consequences}, and (d) follows from
Lemma~\ref{pierce-lemma}.
\end{proof}

The space~$\omega_1$ of Example~\ref{omega1} is first countable and
Hausdorff, hence sequential and a $k$-space, so it is in $\Seq$ and in
$\CGH$, and it is boolean compact and not compact. The space of
Example~\ref{countable-example} is Hausdorff and countably based, so
it lives in all three categories, and it is boolean compact and not
compact.

Partition compactness has the following closure properties.

\begin{proposition}
\leavevmode
\begin{enumerate}
\item[(a)] A continuous image of a partition compact space is
partition compact.
\item[(b)] A clopen subspace of a partition compact space is partition
compact.
\item[(c)] The product in $\Cat$ of two boolean compact spaces
in~$\Cat$ is boolean compact.
\item[(d)] The topological product of two partition compact spaces
in~$\Cat$ is partition compact.
\end{enumerate}
\end{proposition}

\begin{proof}
(a) By Lemma~\ref{partitions}(c), since a continuous map from the
image to $\N$ composes with the given map.

(b) A partition of the subspace into open sets, together with its
 complement if this is nonempty, is a partition of the space into open
 sets.

(c) For boolean compact spaces $X$ and~$Y$, the exponential
$2^{X \times Y}$ is isomorphic to $(2^X)^Y$ by cartesian closedness,
the morphism~$A_X$ induces a morphism $(2^X)^Y \to 2^Y$
(Section~\ref{subsec-generated}), and the composite of this morphism
with $A_Y$ corresponds to $A_{X \times Y}$ under the isomorphism,
since it takes the value~$1$ precisely at the map~$p$ with
$p(x,y) = 1$ for all $x$ and~$y$.

(d) The topology of the topological product is coarser than that of
the product in~$\Cat$, so that a partition of it into open sets is
also one of the product in~$\Cat$, which is partition compact by (c)
and Theorem~\ref{main}.
\end{proof}

Closed subspaces need not be partition compact, as $\N$ is closed
in~$\R$. For topological spaces in general, the product of two
partition compact spaces need not be partition compact:
Engelking~\cite[Example~3.10.19]{engelking1989} gives two countably
compact subspaces of~$\beta\N$ whose product contains an infinite
clopen discrete subspace, and remarks that neither of them is a
$k$-space~\cite[page~206]{engelking1989}. For the pseudocompactness of
Tychonoff spaces, the counterparts of part~(d)
are~\cite[Theorem~3.10.26 and Corollary~3.10.28]{engelking1989}, in
which one of the two factors is a $k$-space or a sequential space.

\subsection{Characterizations of boolean compactness by clopen
  projections}

In this subsection, products and exponentials are taken in~$\Cat$. For
spaces~$X$ and $Y$ in $\Cat$, the projection
$\pi \colon X \times Y \to Y$ is an open map, and hence it is a clopen
map if and only if it maps clopen sets to closed sets. Indeed, for
$x \in X$ the map $Y \to X \times Y$ sending $y$ to $(x,y)$ is a
morphism, whose components are the constant map with value~$x$ and the
identity, so for $U$ open in $X \times Y$ the set
$\pi(U) = \bigcup_{x \in X} \{y : (x,y) \in U\}$ is open.

In condition~(e) of the following theorem, the product
$X \times \NInf$ of $\Cat$ is the topological product. Indeed, $\NInf$
is in $\Cat$ and exponentiable in $\Top$, being compact and Hausdorff,
so the topological product $X \times \NInf$ is generated by the
generating spaces
of~$\Cat$~\cite[Theorem~5.4(ii)]{escardo-lawson-simpson2004}, and
hence it is the product of~$\Cat$ (Section~\ref{subsec-generated} and
Definition~\ref{general-setting}). So (e) is a condition on $X$ as a
topological space, with no reference to~$\Cat$.

\begin{theorem}\label{clopen-projections}
Let $X$ be a space in $\Cat$, and let $Y$ range over the spaces
in~$\Cat$. The following are equivalent.
\begin{enumerate}
\item[(a)] $X$ is boolean compact.
\item[(b)] For every $Y$ and every clopen subset~$C$ of $X \times Y$,
the set $\{y \in Y : X \times \{y\} \subseteq C\}$ is clopen.
\item[(c)] Every projection $X \times Y \to Y$ is a clopen~map.
\item[(d)] The projection $X \times 2^X \to 2^X$ maps clopen sets to
clopen sets.
\item[(e)] The projection $X \times \NInf\to \NInf$ maps clopen sets
to clopen sets.
\end{enumerate}
\end{theorem}

\begin{proof}
(a) implies (b). Let $\chi \colon X \times Y \to 2$ be the
characteristic map of~$C$, which is continuous because $C$ is clopen.
By cartesian closedness, the map $\lambda \colon Y \to 2^X$ with
$\lambda(y)(x) = \chi(x,y)$ is continuous, and $A_X \circ \lambda$ is
the characteristic map of $\{y : X \times \{y\} \subseteq C\}$. By (a)
this composite is continuous, so the set is clopen.

(b) implies (c), because the projection of a clopen set~$C$ is the
complement of $\{y : X \times \{y\} \subseteq (X \times Y) \setminus
C\}$. And (c) implies (d) and (e), because $2^X$ and $\NInf$ are
spaces in~$\Cat$.

(d) implies (a). The set $E = \{(x,p) : p(x) = 0\}$ is clopen in
$X \times 2^X$, as the preimage of $0$ under evaluation, and its
projection is the complement of $\{c_1\}$ in~$2^X$. By (d) this
complement is clopen, so $\{c_1\}$ is open, and $X$ is boolean compact
by Lemma~\ref{c1-open}.

(e) implies (a). By the paragraph before the theorem, (e) says that
the projection of the topological product $X \times \NInf$ maps clopen
sets to clopen sets. So $X$ is partition compact by
Proposition~\ref{clopen-projection-top}, and boolean compact by
Theorem~\ref{main}.
\end{proof}

\section{Agreement of the notions of compactness}\label{sec-agree}

We first prove a standard lemma on compact totally separated spaces
(see e.g.~\cite[II.4.2]{johnstone1982}), then treat the sequential
spaces, the QCB spaces and the compactly generated Hausdorff spaces in
turn, and close with the Kleene--Kreisel spaces.
Throughout this section, $\Cat$ is one of $\Seq$, $\QCB$ and~$\CGH$.

The two conditions of this section under which boolean compactness
agrees with compactness say that $X$ is recovered from its zero
dimensional reflection~$\Z X$ by the coreflection of the category:
$X = S(\Z X)$ in $\Seq$ and $\QCB$, in which case we call~$X$
sequentially zero dimensional, and $X = k(\Z X)$ in $\CGH$, in which
case we call~$X$ compactly zero dimensional.
Lemma~\ref{function-spaces} verifies the first condition for the
spaces of maps into discrete spaces, and
Theorem~\ref{kk-characterization}, the main result of the section,
applies it to the Kleene--Kreisel spaces. The two conditions originate
in~\cite{escardo2008}. That $X$ is the $k$-ification of~$\Z X$, which
is the condition of Theorem~\ref{main-cgh}, is proved there for the
Kleene--Kreisel spaces~\cite[Lemma~2.6]{escardo2008}. That $X$ is the
sequential coreflection of a zero dimensional Hausdorff space, which
for sequential spaces amounts to total separatedness together with
sequential zero dimensionality, is the hypothesis of a theorem of
Schr\"oder reported there~\cite[Section~8.7]{escardo2008}. And the
counterpart of Theorem~\ref{kk-characterization} in the setting of
that paper is~\cite[Lemma~5.5]{escardo2008}. That paper works with
domains~\cite{egli-constable1976,smyth1977}, and it reaches the
Kleene--Kreisel spaces as quotients of the sets of total elements of
domains~\cite[Sections~2.3 and~2.5]{escardo2008}. Here we work
directly with the spaces.

\begin{lemma}\label{separate-compact}
Let $X$ be totally separated, let $K \subseteq X$ be compact, and let
$x \notin K$. Then there is a clopen set~$C$ with $K \subseteq C$ and
$x \notin C$. Consequently, a compact totally separated space is zero
dimensional.
\end{lemma}

\begin{proof}
Since $x \notin K$, total separatedness provides, for each $k \in K$,
a clopen set containing $k$ and not~$x$. As $K$ is compact, finitely
many of them cover~$K$, and their union is the required~$C$. If $X$ is
compact, let $U$ be open with $x \in U$. Then $X \setminus U$ is
closed, hence compact, so by the first part there is a clopen set~$D$
containing it and not~$x$, and $X \setminus D$ is a clopen
neighbourhood of $x$ contained in~$U$. So the clopen sets form a base.
\end{proof}

\subsection{Sequential spaces}

\begin{definition}
A space~$X$ is
\emph{sequentially zero dimensional}
if every sequence
converging to $x$ in $\Z X$ converges to $x$ in $X$, that is, if $x_n
\to x$ whenever every clopen set containing $x$ contains $x_n$ for all
large~$n$.
\end{definition}

Since $\Z X$ is coarser than $X$, the space~$X$ is sequentially zero
dimensional if and only if~$X$ and $\Z X$ have the same convergent
sequences with the same limits. For a sequential space~$X$ this says
that $X = S(\Z X)$, by Lemma~\ref{coreflection}(a), because sequential
spaces with the same convergent sequences have the same sequentially
open sets, and hence the same open sets. Zero dimensional spaces are
sequentially zero dimensional.

\begin{theorem}\label{main-seq}
Let $X$ be a Lindel\"of sequential space that is sequentially zero
dimensional and satisfies
\begin{enumerate}
\item[(K)]
if $\Z X$ is compact, then $\Z X$ is sequentially compact.
\end{enumerate}
Then the following are equivalent.
\begin{enumerate}
\item[(a)] $X$ is compact.
\item[(b)] $X$ is sequentially compact.
\item[(c)] $X$ is boolean compact.
\end{enumerate}
\end{theorem}

\begin{proof}
(a) implies (c) by Corollary~\ref{consequences}(a). If (c) holds, then
$\Z X$ is compact by Corollary~\ref{consequences}(c), and sequentially
compact by (K), so every sequence in $X$ has a subsequence converging
in $\Z X$, which converges in $X$ because $X$ is sequentially zero
dimensional. Hence (c) implies (b). Finally, a sequentially compact
space is countably compact, and a countably compact Lindel\"of space
is compact, so (b) implies (a).
\end{proof}

\begin{lemma}\label{K-sufficient}
Let $X$ be a totally separated sequential space. Then $X$ satisfies
(K) in each of the following cases.
\begin{enumerate}
\item[(a)] $X$ is zero dimensional.
\item[(b)] Some countable family of clopen sets separates the points
of~$X$.
\end{enumerate}
\end{lemma}

\begin{proof}
(a) Here $\Z X = X$, which is Hausdorff. If it is compact, it is
sequentially compact by Lemma~\ref{seq-cc}(b).

(b) Let $D_1, D_2, \ldots$ be clopen sets separating the points. The
map $\Z X \to 2^{\N}$ sending $x$ to the sequence of values at $x$ of
the characteristic functions of the $D_k$ is continuous and injective.
If $\Z X$ is compact, this map is an embedding of $\Z X$ into the
Cantor space~$2^{\N}$, which is metrizable, so $\Z X$ is a compact
metrizable space and hence sequentially compact.
\end{proof}

The space of Example~\ref{countable-example} is Lindel\"of, sequential
and totally separated, and the clopen sets of~$\omega^2+1$ form a
countable family separating its points, so that it satisfies~(K) by
Lemma~\ref{K-sufficient}(b). It is boolean compact, but not countably
compact, and hence neither compact nor sequentially compact. It is
not sequentially zero dimensional, since $(i,0) \to \alpha$ in
$\Z X$ as $i \to \infty$, but not in~$X$, where $U_1$ is a
neighbourhood of~$\alpha$ containing no point~$(i,0)$. So sequential
zero dimensionality cannot be
omitted from Theorem~\ref{main-seq}, and the space~$\omega_1$ of
Example~\ref{omega1} shows that Lindel\"ofness cannot be omitted
either.

Let $X$ be totally separated and satisfy the hypotheses of
Theorem~\ref{main-seq} other than~(K), and suppose that $\Z X$ is
compact and not sequentially compact. Then $X$ is boolean compact by
Corollary~\ref{consequences}(c), and it is not sequentially compact,
since $X$ and $\Z X$ have the same convergent sequences, hence not
countably compact by Lemma~\ref{seq-cc}(b), and hence not compact. So
$X$ is a counterexample to Theorem~\ref{main-seq} without~(K), and
conversely, by the proof of that theorem, every totally separated
counterexample is a space of this kind.

\begin{question}\label{drop-K}
Can condition (K) be omitted from Theorem~\ref{main-seq} for totally
separated spaces? A negative answer amounts to a Lindel\"of, totally
separated, sequentially zero dimensional sequential space~$X$ such
that $\Z X$ is compact and not sequentially compact.
\end{question}

\subsection{QCB spaces}

A \emph{network}~\cite{engelking1989} of a space is a
family~$\mathcal{N}$ of subsets such that for every open $U$ and every
$x \in U$ there is $N \in \mathcal{N}$ with $x \in N \subseteq U$.

\begin{lemma}\label{networks}
Let $\mathcal{N}$ be a network of a space~$X$.
\begin{enumerate}
\item[(a)] $\mathcal{N}$ is a network for every coarser topology on
the set~$X$, and its traces on a subspace of $X$ form a network of
that subspace.
\item[(b)] If $\mathcal{N}$ is countable, then $X$ is Lindel\"of.
\item[(c)] If $\mathcal{N}$ is countable and $X$ is compact and
Hausdorff, then $X$ is metrizable.
\end{enumerate}
\end{lemma}

\begin{proof}
(a) An open set of a coarser topology on the set~$X$ is open in~$X$,
and every open set of a subspace~$A$ is the trace of an open set
of~$X$, so the traces $N \cap A$ with $N \in \mathcal{N}$ form a
network of~$A$. (b) See~\cite[Theorem~3.8.12]{engelking1989}. (c) A
compact Hausdorff space with a countable network has a countable
base~\cite[Theorem~3.1.19]{engelking1989}, and a compact Hausdorff
space with a countable base is
metrizable~\cite[Theorem~4.2.8]{engelking1989}.
\end{proof}

Parts (a) and (b) of the following lemma can be found
in~\cite[Theorem~4.5 and
Proposition~4.6]{battenfeld-schroeder-simpson2007}.

\begin{lemma}\label{qcb-basic}
Let $X$ be a QCB space.
\begin{enumerate}
\item[(a)] $X$ has a countable network.
\item[(b)] $X$ is hereditarily Lindel\"of.
\item[(c)] Every closed subspace of $X$ is a QCB space.
\end{enumerate}
\end{lemma}

\begin{proof}
(a) Let $q \colon Z \to X$ be a quotient map with $Z$ countably based,
and let $\mathcal{B}$ be a countable base of~$Z$. If $U$ is open in
$X$ and $x \in U$, choose $z$ with $q(z) = x$ and $B \in \mathcal{B}$
with $z \in B \subseteq q^{-1}(U)$. Then $x \in q(B) \subseteq U$, so
the sets~$q(B)$ form a countable network.

(b) Every subspace of $X$ has a countable network by (a) and
Lemma~\ref{networks}(a), hence is Lindel\"of by
Lemma~\ref{networks}(b).

(c) Let $F \subseteq X$ be closed, and let $q$ be as in (a). The
restriction $q^{-1}(F) \to F$ is a quotient map: if $V \subseteq F$
has closed preimage in the closed set~$q^{-1}(F)$, then $q^{-1}(V)$ is
closed in $Z$, so $V$ is closed in~$X$, and hence in~$F$. And
$q^{-1}(F)$ is countably based.
\end{proof}

\begin{lemma}\label{qcb-K}
A totally separated QCB space~$X$ is Lindel\"of and satisfies~(K).
\end{lemma}

\begin{proof}
The space~$X$ is Lindel\"of by Lemma~\ref{qcb-basic}(b). It has a
countable network by Lemma~\ref{qcb-basic}(a), which is also a network
of~$\Z X$ by Lemma~\ref{networks}(a). The space~$\Z X$ is Hausdorff,
so if it is compact, then it is metrizable by Lemma~\ref{networks}(c),
and hence sequentially compact.
\end{proof}

\begin{theorem}\label{main-qcb}
For a totally separated QCB space~$X$ the following are equivalent.
\begin{enumerate}
\item[(a)] $X$ is compact.
\item[(b)] $X$ is boolean compact and sequentially zero dimensional.
\end{enumerate}
\end{theorem}

\begin{proof}
If $X$ is compact, it is boolean compact by
Corollary~\ref{consequences}(a), and zero dimensional by
Lemma~\ref{separate-compact}, hence sequentially zero dimensional, so
(a) implies~(b). Conversely, Theorem~\ref{main-seq} applies to~$X$ by
Lemma~\ref{qcb-K} and Corollary~\ref{consequences}(b), which says that
$X$ is boolean compact in $\QCB$ if and only if it is boolean compact
in $\Seq$, and so (b) implies~(a).
\end{proof}

\begin{corollary}\label{main-qcb-seq}
For a totally separated, sequentially zero dimensional QCB space~$X$
the following are equivalent.
\begin{enumerate}
\item[(a)] $X$ is compact.
\item[(b)] $X$ is sequentially compact.
\item[(c)] $X$ is boolean compact.
\end{enumerate}
\end{corollary}

\begin{proof}
By Lemma~\ref{qcb-K} and Corollary~\ref{consequences}(b), the
space~$X$ satisfies the hypotheses of Theorem~\ref{main-seq}.
\end{proof}

The space of Example~\ref{countable-example} is countably based,
hence a QCB space, and it is boolean compact and not compact. So
among totally separated boolean compact QCB spaces, the failure of
sequential zero dimensionality is the only obstruction to compactness,
and it does occur.

\subsection{Compactly generated Hausdorff spaces}

\begin{definition}
A totally separated space~$X$ in $\CGH$ is \emph{compactly zero
dimensional}
if every compact subset of $\Z X$ is compact in~$X$.
\end{definition}

Zero dimensional spaces are compactly zero dimensional. Since $\Z X$
is Hausdorff and coarser than $X$, the condition says that $X$ and $\Z
X$ have the same compact subsets, on which the two topologies agree,
because a compact Hausdorff topology has no strictly coarser Hausdorff
topology. As $X$ is a $k$-space, this then says that $X = k(\Z X)$,
and conversely $k(\Z X)$ has the same compact subsets as~$\Z X$.

\begin{theorem}\label{main-cgh}
For a Lindel\"of totally separated space~$X$ in~$\CGH$ the following
are equivalent.
\begin{enumerate}
\item[(a)] $X$ is compact.
\item[(b)] $X$ is boolean compact and compactly zero dimensional.
\end{enumerate}
\end{theorem}

\begin{proof}
If $X$ is compact, it is boolean compact by
Corollary~\ref{consequences}(a), and zero dimensional by
Lemma~\ref{separate-compact}, hence compactly zero dimensional, so (a)
implies~(b). Conversely, if (b) holds, then $\Z X$ is compact by
Corollary~\ref{consequences}(c), and $X$, a compact subset of $\Z X$,
is compact because $X$ is compactly zero dimensional, so (b)
implies~(a).
\end{proof}

 Neither of the conditions that $X$ is Lindel\"of and that $X$ is
compactly zero dimensional can be omitted: $\omega_1$ is zero
dimensional and not Lindel\"of, and the space of
Example~\ref{countable-example} is Lindel\"of and not compactly zero
dimensional, its $\Z X$ being homeomorphic to~$\omega^2+1$. Unlike
Theorem~\ref{main-seq} and Corollary~\ref{main-qcb-seq},
Theorem~\ref{main-cgh} has no counterpart for sequential compactness.
The space~$\beta\N$ is compact, Hausdorff and zero dimensional, so it
satisfies the hypotheses of Theorem~\ref{main-cgh} and is boolean
compact in $\CGH$, but the sequence $0, 1, 2, \ldots$ has no
convergent subsequence, because $\beta\N$ contains no nontrivial
convergent sequence~\cite[Corollary 3.6.15]{engelking1989}.

\subsection{Kleene--Kreisel spaces}\label{subsec-kk}

The \emph{Kleene--Kreisel
  spaces}~\cite{kleene1959,kreisel1959,longley-normann2015} are the
spaces of $\QCB$ obtained from the discrete space~$\N$ by repeatedly
forming exponentials: $\N$ is a Kleene--Kreisel space, and if $X$ and
$Y$ are Kleene--Kreisel spaces, then so is the exponential~$Y^X$
in~$\QCB$. Since $(\N^Z)^X$ is isomorphic to $\N^{Z \times X}$ by
cartesian closedness, induction shows that every Kleene--Kreisel space
other than $\N$ is isomorphic to $\N^Y$ for some finite product~$Y$ of
Kleene--Kreisel spaces.

Building these spaces in the same way in $\Seq$ or in $\CGH$ gives the
same topological spaces. Indeed, the finite products and exponentials
of QCB spaces are the same whether they are calculated in $\QCB$, in
$\Seq$ or in the category of compactly generated
spaces~\cite[Section~7]{escardo-lawson-simpson2004}, and for $\Seq$
see also~\cite{menni-simpson2002}. For $\CGH$ this is the description
of the Kleene--Kreisel spaces by products and exponentials of
compactly generated Hausdorff spaces, which goes back to
Hyland~\cite{hyland1975}, as discussed
in~\cite[Section~2.5]{escardo2008}.

In the following two lemmas, $\Cat$ is $\Seq$ or~$\QCB$.

\begin{lemma}\label{function-spaces}
Let $X$ and $D$ be spaces in $\Cat$ with $D$ discrete. Then $D^X$ is
totally separated and sequentially zero dimensional.
\end{lemma}

\begin{proof}
For $t \in X$ and $d \in D$, the set $\{q : q(t) = d\}$ is clopen,
being the preimage of $\{d\}$ under $\ev_t$, and two distinct maps
differ at some point~$t$. So $D^X$ is totally separated.

Now let $p_n \to p$ in $\Z(D^X)$, and let $x_n \to x$ in~$X$. The map
$u \colon \NInf \to X$ with $u(n) = x_n$ and $u(\infty) = x$ is
continuous, so it induces a morphism $D^X \to D^{\NInf}$ sending $q$
to $q \circ u$ (Section~\ref{subsec-generated}). Since $\NInf$ is a
generating space of~$\Cat$, the exponential~$D^{\NInf}$ is discrete by
Lemma~\ref{probes}(c), so the set
$\{q \in D^X : q \circ u = p \circ u\}$, being the preimage of a
point, is clopen. It contains~$p$, and hence $p_n \circ u = p \circ u$
for all large~$n$. In particular, $p_n(x_n) = p(x_n)$ for all
large~$n$, and $p(x_n) = p(x)$ for all large~$n$, because $p$ is
continuous and $D$ is discrete. So $p_n \to p$ in $D^X$ by
Lemma~\ref{conv-exp}.
\end{proof}

\begin{lemma}\label{stability}
\leavevmode
\begin{enumerate}
\item[(a)] If $X$ is a sequentially zero dimensional sequential space
and $F$ is a closed subset of $X$, then $F$ with the subspace topology
is a sequentially zero dimensional sequential space.
\item[(b)] The product in $\Cat$ of two sequentially zero dimensional
spaces is sequentially zero dimensional.
\end{enumerate}
\end{lemma}

\begin{proof}
(a) Let $U \subseteq F$ be sequentially open in~$F$, and let $x_n \to
x$ in $X$ with $x \in (X \setminus F) \cup U$. If $x \notin F$, then
$x_n \in X \setminus F$ for all large $n$, since $X \setminus F$ is
open. If $x \in U$, then the terms lying in $F$, if there are
infinitely many, form a subsequence converging to $x$, which is
eventually in $U$, and the other terms lie in~$X \setminus F$. So $(X
\setminus F) \cup U$ is sequentially open in $X$, hence open, and $U$
is open in~$F$. The traces on $F$ of clopen subsets of $X$ are clopen
in~$F$. Let $a_n \to a$ in~$\Z F$. For each clopen $C$ of $X$
containing $a$, the trace $C \cap F$ is a clopen set of $F$ containing
$a$, so $a_n \in C$ for all large~$n$. Hence $a_n \to a$ in $\Z X$,
hence in $X$, hence in~$F$.

(b) Let $(x_n,y_n) \to (x,y)$ in $\Z(X \times Y)$. For a clopen $C$
of $X$ containing $x$, the set $C \times Y$ is clopen in $X \times Y$,
so $x_n \in C$ for all large~$n$. Hence $x_n \to x$ in $\Z X$, and so
in~$X$. Likewise $y_n \to y$ in $Y$, and $(x_n,y_n) \to (x,y)$ in $X
\times Y$.
\end{proof}

\begin{example}\label{kleene-kreisel}
By Lemma~\ref{function-spaces}, the Kleene--Kreisel space~$\N
^{\N^{\N}}$ is totally separated and sequentially zero dimensional.
It is not zero dimensional: a zero dimensional $T_1$ space is regular,
and this space is not regular, by a theorem of
Schr\"oder~\cite{schroeder2009}.
\end{example}

By Example~\ref{kleene-kreisel}, a closed subspace of a finite product
of Kleene--Kreisel spaces need not be zero dimensional, but it is zero
dimensional when it satisfies the equivalent conditions of the
following theorem. In it, the finite products of Kleene--Kreisel
spaces are taken in~$\QCB$, or, which gives the same spaces, in $\Seq$
or in~$\CGH$, as discussed above.

\begin{theorem}\label{kk-characterization}
For a closed subspace~$F$ of a finite product of Kleene--Kreisel
spaces the following are equivalent.
\begin{enumerate}
\item[(a)] $F$ is compact.
\item[(b)] $F$ is countably compact.
\item[(c)] $F$ is sequentially compact.
\item[(d)] $F$ is boolean compact, in $\Seq$, $\QCB$ or~$\CGH$.
\item[(e)] $F$ is mildly countably compact.
\item[(f)] $F$ is partition compact.
\item[(g)] The space~$\Z F$ is compact.
\end{enumerate}
If they hold, then $F$ is zero dimensional and metrizable, and, if $F$
is nonempty, it is a retract of the Cantor space~$2^{\N}$.
\end{theorem}

\begin{proof}
The Kleene--Kreisel spaces are totally separated and sequentially zero
dimensional, the discrete space~$\N$ trivially and the others by
Lemma~\ref{function-spaces}, because they are isomorphic to
spaces~$\N^Y$. Both properties pass to finite products and to closed
subspaces: sequential zero dimensionality by Lemma~\ref{stability},
and total separatedness because the
trace $C \cap A$ of a clopen set~$C$ on a subspace~$A$ is clopen
in~$A$, while $C \times Y$ is clopen in $X \times Y$. So $F$, which is
a QCB space by Lemma~\ref{qcb-basic}(c), is a Lindel\"of, totally
separated, sequentially zero dimensional QCB space, by
Lemma~\ref{qcb-basic}(b).
Being Hausdorff and sequential, $F$ is a $k$-space, as observed in
Section~\ref{subsec-cgh}, and hence it is in $\CGH$, where, by
Corollary~\ref{consequences}(b), it is boolean compact if and only if
it is boolean compact in $\Seq$ and in~$\QCB$. Hence (d) implies (a)
by Theorem~\ref{main-qcb}, (d) is equivalent to (e) and to (f) by
Theorem~\ref{main} and Lemma~\ref{partitions}, and to (g) by
Corollary~\ref{consequences}(c). If $F$ is compact, then it is
sequentially compact by Corollary~\ref{main-qcb-seq}, so (a) implies
(c),
and it is metrizable by Lemma~\ref{qcb-basic}(a) and
Lemma~\ref{networks}(c). A sequentially compact space is
countably compact, so (c) implies (b), and (b) implies (e) because
clopen sets are open. A
compact totally separated space is zero dimensional by
Lemma~\ref{separate-compact}.

Now let $F$ be compact and nonempty. Being compact and metrizable, $F$
has a countable base, and every clopen subset of $F$, being compact
and a union of basic open sets, is a finite union of them. So $F$ has
countably many clopen sets, and we can list them as $D_0, D_1,
\ldots$, with repetitions if there are only finitely many. The map $e
\colon F \to 2^{\N}$ with $e(x)(n) = 1$ if and only if $x \in D_n$ is
continuous, and it is injective because $F$ is totally separated. As
$F$ is compact and $2^{\N}$ is Hausdorff, $e$ is a homeomorphism onto
a nonempty closed set~$K$. It remains to show that $K$ is a retract of
$2^{\N}$. Let $T$ be the set of finite binary words that are prefixes
of members of $K$. Then $T$ contains the empty word, every word in $T$
has a one-letter extension in $T$, and, since $K$ is closed, $K$
consists of the sequences all of whose prefixes are in~$T$. For
$\alpha \in 2^{\N}$, let $r(\alpha) = \alpha$ if $\alpha \in K$.
Otherwise, let $s$ be the longest prefix of $\alpha$ in $T$, and let
$r(\alpha)$ be the sequence that extends $s$ and continues each of its
prefixes~$t$ of length at least that of $s$ with the letter~$0$ if $t0
\in T$, and with the letter~$1$ otherwise. All prefixes of $r(\alpha)$
are in $T$, so $r(\alpha) \in K$, and $r$ is the identity on~$K$. The
first $n$ letters of $r(\alpha)$ depend only on the first $n$ letters
of $\alpha$, so $r$ is continuous, and $e^{-1} \circ r \colon 2^{\N}
\to F$ satisfies $(e^{-1} \circ r) \circ e = \id_F$.
\end{proof}

The spaces~$F$ of Theorem~\ref{kk-characterization} also satisfy the
condition of Theorem~\ref{main-cgh}. Indeed, every totally separated,
sequentially zero dimensional QCB space~$X$ is compactly zero
dimensional: a compact subset~$C$ of~$\Z X$ is metrizable, by
Lemma~\ref{qcb-basic}(a) and Lemma~\ref{networks}, hence sequentially
compact, and its convergent sequences converge in~$X$, so that $C$ is
sequentially compact in~$X$, hence countably compact, and, being
Lindel\"of by Lemma~\ref{qcb-basic}(b), compact.

\section{Boolean compactness in the category of topological
  spaces}\label{sec-top}

We now characterize the spaces~$X$ for which the exponential~$2^X$
exists in $\Top$, and we describe boolean compactness in $\Top$ for
them. The category~$\Top$ is not cartesian closed, but some
exponentials exist in~it: for the Sierpi\'nski space~$\Sierp$, which
consists of an isolated point and a limit point, the
exponential~$\Sierp^X$ exists exactly when $X$ is core-compact (a
condition recalled in Section~\ref{subsec-top-exp}), in which case the
exponential~$Y^X$ exists for all topological spaces~$Y$ (see
e.g.~\cite[Corollary~3.2 and Theorem~5.3]{escardo-heckmann2001}).
Products are now topological products, rather than the products of the
three categories of Section~\ref{sec-prelims}. An exponential of $2$
by $X$ is a space~$E$ with a continuous map
$\varepsilon \colon E \times X \to 2$ such that for every space~$Z$
and every continuous map $f \colon Z \times X \to 2$ there is a unique
continuous map $\bar f \colon Z \to E$ with
$\varepsilon \circ (\bar f \times \id_X) = f$.

\subsection{Existence of the
  exponential \texorpdfstring{$2^X$}{2\textasciicircum
    X}}\label{subsec-top-exp}

For a clopen set~$D$ and a subset~$V$ of $X$, we write $[D]_V$ for the
set of clopen subsets~$D'$ of $X$ with $D' \cap V = D \cap V$. The
topology of~$2^X$ will be generated by sets of this form. For a
subset~$U$ of~$X$, we write $\clz U$ for the closure of $U$ in~$\Z X$.
Since the clopen sets form a base of $\Z X$ and are closed under
complements, $\clz U$ is the intersection of the clopen sets
containing $U$, so $V \subseteq \clz U$ precisely when every clopen
set that meets $V$ meets~$U$.

\begin{definition}
An open subset~$V$ of a space~$X$ is \emph{zero dimensionally way
below}~$X$, written $V \llz X$, if every open cover of $X$ has a finite
subfamily whose union~$U$ satisfies $V \subseteq \clz U$.
\end{definition}

So $X \llz X$ exactly when every open cover of $X$ has a finite
subfamily whose union meets every nonempty clopen~set. A dense subset
of $X$ is dense in the coarser space~$\Z X$, so $X \llz X$ whenever
$X$ is almost compact. The relation~$\llz$ weakens the way below
relation, which asks some finite subfamily to cover~$V$, and which is
the one used in the study of relative compactness~\cite{escardo2020}.
That relation gives core-compactness: a space~$X$ is
\emph{core-compact}
if for every open
set~$O$ and every $x \in O$ there is an open set~$V$ with $x \in V$
such that every open cover of $O$ has a finite subfamily
covering~$V$. We follow the treatment of $\Sierp$
in~\cite{escardo-heckmann2001}, with the clopen sets in place of the
open sets and $\llz$ in place of the way below relation.

\begin{lemma}\label{top-agree}
\leavevmode
\begin{enumerate}
\item[(a)] For a clopen set~$D$ and subsets~$U$ and $V$ of $X$, we
have $[D]_U \subseteq [D]_V$ if and only if $V \subseteq \clz U$.
\item[(b)] For a clopen set~$D$ and subsets~$V_1$ and $V_2$ of $X$, we
have $[D]_{V_1} \cap [D]_{V_2} = [D]_{V_1 \cup V_2}$, and $[D']_{V_1}
= [D]_{V_1}$ for every $D' \in [D]_{V_1}$.
\item[(c)] If $V \llz X$, then $V' \llz X$ for every open set $V'
\subseteq V$, and if $V_1 \llz X$ and $V_2 \llz X$, then $V_1 \cup V_2
\llz X$.
\end{enumerate}
\end{lemma}

\begin{proof}
(a) Suppose that $V \subseteq \clz U$, and let $D' \in [D]_U$. The
clopen set $R = (D \setminus D') \cup (D' \setminus D)$ misses $U$, so
its complement is a clopen set containing $U$, and hence
containing~$V$. So $R$ misses $V$, and $D' \in [D]_V$. Conversely, if
$V$ is not contained in $\clz U$, there is a clopen set~$R$ that
misses $U$ and meets $V$, and the clopen set $(D \setminus R) \cup (R
\setminus D)$ lies in $[D]_U$ and not in~$[D]_V$.

(b) A clopen set agrees with $D$ on $V_1 \cup V_2$ precisely when it
agrees with $D$ on $V_1$ and on $V_2$, and agreement on $V_1$ is an
equivalence relation.

(c) The first statement is immediate. For the second, the union of the
finite subfamilies obtained for $V_1$ and for $V_2$ works for $V_1
\cup V_2$, because closure in $\Z X$ is monotone.
\end{proof}

\begin{lemma}\label{top-clopen}
Let $Z$ be a space, let $W \subseteq Z \times X$, and let $W_z = \{x :
(z,x) \in W\}$ for $z \in Z$. Then $W$ is clopen if and only if every
$W_z$ is clopen and for all $z \in Z$ and $x \in X$ there are open
neighbourhoods~$A$ of $z$ and $V$ of $x$ such that $W_{z'} \cap V =
W_z \cap V$ for all $z' \in A$.
\end{lemma}

\begin{proof}
If $W$ is clopen, its sections are clopen, being preimages of $W$
under the maps $x \mapsto (z,x)$. For $(z,x) \in W$ there is a basic
open set $A \times V$ with $(z,x) \in A \times V \subseteq W$, and
then $W_{z'} \cap V = V = W_z \cap V$ for $z' \in A$. The same
argument applied to the complement of $W$ deals with the points $(z,x)
\notin W$. Conversely, let $A$ and $V$ be as in the statement
for~$(z,x)$. If $(z,x) \in W$, then $A \times (V \cap W_z)$ is an open
neighbourhood of $(z,x)$ contained in $W$, and if $(z,x) \notin W$,
then $A \times (V \setminus W_z)$ is an open neighbourhood of $(z,x)$
disjoint from~$W$. So $W$ and its complement are open.
\end{proof}

\begin{theorem}\label{top-exponential}
The exponential~$2^X$ exists in $\Top$ if and only if every point of
$X$ lies in an open set~$V$ with $V \llz X$. In this case, it is the
set~$\Clopen(X)$ with the topology generated by the sets~$[D]_V$ with
$D$ clopen and $V \llz X$, and with the evaluation map that sends
$(D,x)$ to $1$ exactly when $x \in D$.
\end{theorem}

\begin{proof}
Suppose that every point lies in an open set $V \llz X$, and let $E$
be $\Clopen(X)$ with the stated topology. The sets~$[D]_V$ with $V
\llz X$ form a base. They cover~$E$, because $\emptyset \llz X$, and
if $D$ lies in $[D_1]_{V_1} \cap [D_2]_{V_2}$, then $[D]_{V_1 \cup
V_2}$ contains $D$ and is contained in both, and $V_1 \cup V_2 \llz
X$, by Lemma~\ref{top-agree}. The evaluation map~$\varepsilon$ is
continuous: given $(D,x)$, choose an open set $V \llz X$ containing
$x$, and let $V' = V \cap D$ if $x \in D$ and $V' = V \setminus D$
otherwise. Then $V' \llz X$, and $\varepsilon$ is constant on the
neighbourhood $[D]_{V'} \times V'$ of~$(D,x)$.

Let $f \colon Z \times X \to 2$ be continuous, and let $W =
f^{-1}(1)$. A function $g \colon Z \to E$ satisfies $\varepsilon \circ
(g \times \id_X) = f$ precisely when $g(z) = W_z$ for every $z$, so it
remains to show that this function~$g$ is continuous. Let $z \in Z$,
and let $[D]_V$ be a basic open set containing $W_z$, so that $[D]_V =
[W_z]_V$ by Lemma~\ref{top-agree}(b). By Lemma~\ref{top-clopen}, each
$y \in X$ has an open neighbourhood~$V_y$, and $z$ has an open
neighbourhood~$A_y$, such that $W_{z'} \cap V_y = W_z \cap V_y$ for
$z' \in A_y$. As $V \llz X$, there are $y_1, \ldots, y_n$ such that $U
= V_{y_1} \cup \cdots \cup V_{y_n}$ satisfies $V \subseteq \clz U$.
For $z'$ in the neighbourhood $A_{y_1} \cap \cdots \cap A_{y_n}$ of
$z$, we have $W_{z'} \in [W_z]_U \subseteq [W_z]_V = [D]_V$, by
Lemma~\ref{top-agree}. So $g$ is continuous, and $E$ is an exponential
of $2$ by~$X$. This also gives the last statement, since exponentials
are unique up to isomorphism.

Conversely, let $E$ with $\varepsilon$ be an exponential of $2$
by~$X$. The universal property for the one-point space shows that $p
\mapsto \{x : \varepsilon(p,x) = 1\}$ is a bijection from $E$ to
$\Clopen(X)$, so we may take $E$ to be $\Clopen(X)$ with some
topology, and $\varepsilon(D,x) = 1$ exactly when $x \in D$. Then a
function $g \colon Z \to E$ is continuous if and only if the set $W_g
= \{(z,x) : x \in g(z)\}$ is clopen in $Z \times X$. Indeed, if $g$ is
continuous, then $W_g$ is the preimage of $1$ under $\varepsilon \circ
(g \times \id_X)$, and if $W_g$ is clopen, then the universal property
gives a continuous map $Z \to E$ sending $z$ to the section of $W_g$
at $z$, which is~$g(z)$.

Fix a clopen set~$D$, let $\mathcal{N}$ be its neighbourhood filter in
$E$, and let $\mathcal{F}$ be a filter on the set~$\Clopen(X)$. Let
$Z_{\mathcal{F}}$ be the set $\Clopen(X) \cup \{*\}$, with a new
point~$*$, in which the points of $\Clopen(X)$ are isolated and the
open neighbourhoods of $*$ are the sets $\{*\} \cup S$ with $S \in
\mathcal{F}$, and let $g \colon Z_{\mathcal{F}} \to E$ be the identity
on $\Clopen(X)$ with $g(*) = D$. Then $g$ is continuous if and only if
$\mathcal{N} \subseteq \mathcal{F}$. On the other hand, by
Lemma~\ref{top-clopen}, the set~$W_g$ is clopen if and only if for
every $x \in X$ there are $S \in \mathcal{F}$ and an open
neighbourhood~$V$ of $x$ with $S \subseteq [D]_V$, since the
conditions at the isolated points hold trivially. Hence $$\mathcal{N}
\subseteq \mathcal{F} \iff \text{every } x \in X \text{ has an open
neighbourhood } V \text{ with } [D]_V \in \mathcal{F}. \qquad
(\dagger)$$ Applying $(\dagger)$ to $\mathcal{F} = \mathcal{N}$, each
$x$ lies in an open set~$V$ with $[D]_V \in \mathcal{N}$. We show that
$V \llz X$. Let $\mathcal{U}$ be an open cover of $X$, choose $U_y \in
\mathcal{U}$ containing $y$ for each $y \in X$, and let $\mathcal{F}$
be the filter generated by the sets~$[D]_{U_y}$, which all
contain~$D$. By $(\dagger)$, taking $U_x$ as the neighbourhood of
each~$x$, we have $\mathcal{N} \subseteq \mathcal{F}$, so $[D]_V \in
\mathcal{F}$, and there are $y_1, \ldots, y_n$ with
$[D]_{U_{y_1}} \cap \cdots \cap [D]_{U_{y_n}} \subseteq [D]_V$. By
Lemma~\ref{top-agree}, the left hand side is $[D]_U$ for $U = U_{y_1}
\cup \cdots \cup U_{y_n}$, and $V \subseteq \clz U$.
\end{proof}

\begin{corollary}\label{top-cases}
\leavevmode
\begin{enumerate}
\item[(a)] If $X$ is core-compact, then $2^X$ exists in~$\Top$.
\item[(b)] If $X$ has only finitely many clopen subsets, for instance
if $X$ is connected, then $X \llz X$, and $2^X$ exists in $\Top$ and
is the finite discrete space~$\Clopen(X)$.
\item[(c)] If $X$ is zero dimensional, then $2^X$ exists in $\Top$ if
and only if every point of $X$ has a compact neighbourhood.
\item[(d)] The space~$X$ of Example~\ref{countable-example} satisfies
$X \llz X$, so $2^X$ exists in $\Top$, although $X$ is Hausdorff and
not locally compact, and hence not core-compact.
\end{enumerate}
\end{corollary}

\begin{proof}
(a) Given $x$, core-compactness applied to $O = X$ gives an open
neighbourhood~$V$ of $x$ with $V \llz X$.

(b) We may assume that $X$ is nonempty. Let $B_1, \ldots, B_m$ be the
minimal nonempty clopen sets, which partition~$X$, every clopen set
being a union of some of them. Given an open cover, choose $b_i \in
B_i$ and members~$U_i$ of the cover with $b_i \in U_i$. A clopen
set~$C$ containing $U_1 \cup \cdots \cup U_m$ meets each $B_i$, and $C
\cap B_i$ is a nonempty clopen subset of $B_i$, so $B_i \subseteq C$.
Hence $C = X$, and $X \llz X$. So the sets $[D]_X = \{D\}$ are basic
open sets, and the exponential is discrete.

(c) If every point has a compact neighbourhood~$N$, then the interior
$V$ of $N$ satisfies $V \llz X$, since every open cover of $X$ has a
finite subfamily covering~$N$. Conversely, let $x \in X$, let $V \llz
X$ be an open set containing $x$, and let $K \subseteq V$ be a clopen
neighbourhood of~$x$. Then $K \llz X$ by Lemma~\ref{top-agree}(c). Let
$\mathcal{W}$ be a cover of $K$ by open subsets of~$X$. The clopen
subsets of $K$ contained in members of $\mathcal{W}$ cover~$K$,
because $X$ is zero dimensional, and together with $X \setminus K$
they form an open cover of~$X$. It has a finite subfamily whose
union~$U$ satisfies $K \subseteq \clz U$. But $U$ is clopen, being a
finite union of clopen sets, so $K \subseteq U$, and finitely many
members of $\mathcal{W}$ cover~$K$. So $K$ is a compact neighbourhood
of~$x$.

(d) The space~$X$ is almost compact by
Example~\ref{countable-example}, so $X \llz X$.

The space~$X$ is not locally compact at~$\alpha$. A neighbourhood
$N$ of~$\alpha$ contains some~$U_k$. If $N$ were compact, it would
be closed in the Hausdorff space~$X$, so it would contain the closure
of~$U_k$, and hence all points $(i,0)$ with $i \geq k$. But
$D = \{(i,0) : i \geq 1\}$ is closed and discrete in~$X$, so a
compact subset of~$X$ contains only finitely many points of~$D$.
For Hausdorff spaces, core-compactness is equivalent to local
compactness~\cite{gierz-et-al1980}, so $X$ is not core-compact.
\end{proof}

In particular, for the rationals~$\Q$ and the Baire space~$\N^{\N}$,
the exponentials~$2^{\Q}$ and $2^{\N^{\N}}$ do not exist in $\Top$,
by Corollary~\ref{top-cases}(c), since both are zero dimensional and
no point of either has a compact neighbourhood. But $\Q$ and $\N^{\N
}$ are countably based and Hausdorff, so they are spaces in $\Seq$,
$\QCB$ and $\CGH$, where these two exponentials do exist.

\subsection{The boolean compact topological spaces}

\begin{definition}
A space~$X$ is
\emph{boolean compact in~$\Top$}
if the
exponential~$2^X$ exists in $\Top$ and the universal quantifier $A_X
\colon 2^X \to 2$, which sends $D$ to $1$ precisely when $D = X$, is
continuous.
\end{definition}

\begin{proposition}\label{top-bc}
Suppose that the exponential~$2^X$ exists in $\Top$. Then the
following are equivalent.
\begin{enumerate}
\item[(a)] $X$ is boolean compact in $\Top$.
\item[(b)] The exponential~$2^X$ is discrete.
\item[(c)] Every open cover of $X$ has a finite
subfamily whose union meets every nonempty clopen set, that is, $X
\llz X$.
\end{enumerate}
In this case, $X$ is mildly compact, that is, $\Z X$ is compact, and
hence $X$ is partition compact.
\end{proposition}

\begin{proof}
For $x \in X$, the map $D \mapsto \varepsilon(D,x)$ is continuous, so
the points of $2^X$ are closed, and $A_X$ is continuous exactly when
$\{X\}$ is open. If $X \llz X$, then every singleton $\{D\} = [D]_X$
is a basic open set, so $2^X$ is discrete, and in particular $\{X\}$
is open. Conversely, if $\{X\}$ is open, it contains a basic open
set~$[D]_V$ containing $X$, with $V \llz X$. Then $[X]_V = [D]_V
\subseteq \{X\}$ by Lemma~\ref{top-agree}(b), so every clopen set
containing $V$ is $X$, that is, $\clz V = X$. Given an open cover of
$X$, a finite subfamily whose union~$U$ satisfies $V \subseteq \clz U$
also satisfies $X = \clz V \subseteq \clz U$. Finally, if $X \llz X$
and $\mathcal{P}$ is a cover of $X$ by clopen sets, then some
finite subfamily of $\mathcal{P}$ has a union $W$ that meets every
nonempty clopen set. Then $W$ is clopen, and if its complement $X
\setminus W$ were nonempty, $W$ would have to meet the clopen set $X
\setminus W$, which is impossible, and so $W$ is $X$, which shows that
$X$ is mildly compact.
\end{proof}

So boolean compactness in $\Top$ implies mild compactness, which
implies partition compactness, and the space~$\omega_1$ of
Example~\ref{omega1}, which is zero dimensional and not compact, shows
that the second implication cannot be reversed. The first implication
cannot be reversed either, among the spaces whose exponential exists
in~$\Top$, as the following example shows.

\begin{example}
Let $\mathcal{A}$ be an infinite family of infinite subsets of~$\N$ in
which any two distinct members have finite intersection, and which is
maximal with this property. Let $\Psi = \N \cup \mathcal{A}$ be the
\emph{Mr\'owka--Isbell space}
of~$\mathcal{A}$~\cite[Section~1]{hernandez-hrusak2018}, in which the
points of~$\N$ are isolated and a member~$A$ of~$\mathcal{A}$ has the
neighbourhoods $\{A\} \cup (A \setminus F)$ with $F$ finite. It is a
locally compact Hausdorff
space~\cite[Exercise~3.6.I(a)]{engelking1989}. Let $H$ be the hedgehog
with one spine, a copy of the interval~$[0,1]$, for each member
of~$\mathcal{A}$~\cite[Example~4.1.5]{engelking1989}. Let $X$ be
obtained from the disjoint union of $\Psi$ and~$H$ by identifying each
point~$A$ of~$\mathcal{A}$ with the end point~$t_A$ of its spine,
which we call its \emph{tip}, so that a subset of~$X$ is open when its
traces on $\Psi$ and on~$H$ are open. Then $X$ is mildly compact, the
exponential~$2^X$ exists in $\Top$, and $X$ is not boolean compact
in~$\Top$. \noqed
\end{example}

\begin{proof}
The points of $\N$ are isolated in~$X$, and $H$ is a closed subspace
of~$X$. For $A \in \mathcal{A}$, let $V_A$ consist of the points
of~$A$ together with the points of the spine of~$A$ at distance less
than $1/2$ from~$t_A$. It is an open neighbourhood of~$t_A$ that
contains no other tip, and its closure is compact, being the union of
a closed segment of the spine with the compact subset $A \cup \{t_A\}$
of~$\Psi$.

The clopen subsets of~$X$ are the finite subsets of $\N$ and their
complements. These sets are clopen. Conversely, let $W$ be clopen.
Since $H$ is connected, $W$ contains $H$ or is disjoint from it, and,
replacing $W$ by its complement if necessary, we may assume that it
contains~$H$. Then $A \setminus W$ is finite for every
$A \in \mathcal{A}$, so $\N \setminus W$ has finite intersection with
every member of~$\mathcal{A}$, and hence it is finite, by maximality.
It follows that $X$ is mildly compact, because in a cover of $X$ by
clopen sets a member that contains a point of~$H$ has finite
complement.

Every point of $X$ lies in an open set~$V$ with $V \llz X$, so that
$2^X$ exists in $\Top$ by Theorem~\ref{top-exponential}. The points
of~$\N$ and the tips have compact neighbourhoods, so this holds for
them as in the proof of Corollary~\ref{top-cases}(c). A point of~$H$
that is not a tip lies in an open subset~$V$ of~$H$ that contains no
tip. A clopen set that meets this~$V$ contains~$H$, so it meets every
member of an open cover that contains the point.

Finally, the singletons of the points of~$\N$, the sets~$V_A$, and the
set of the points of~$H$ that are not tips form an open cover of~$X$.
The union~$U$ of finitely many of its members contains, of the points
of~$\N$, only those of finitely many members $A_1, \ldots, A_k$
of~$\mathcal{A}$ and of a finite set. A further member~$B$
of~$\mathcal{A}$ has finite intersection with each~$A_i$, so $U$ omits
infinitely many points~$n$ of~$B$, and it is disjoint from the
nonempty clopen sets~$\{n\}$ for these~$n$. So $X \llz X$ fails, and
$X$ is not boolean compact in $\Top$, by Proposition~\ref{top-bc}.
\end{proof}

\begin{corollary}\label{top-bc-cases}
\leavevmode
\begin{enumerate}
\item[(a)] Almost compact spaces and connected spaces are boolean
compact in~$\Top$. In particular, so are compact spaces and the space
of Example~\ref{countable-example}.
\item[(b)] A zero dimensional space is boolean compact in $\Top$ if
and only if it is compact.
\item[(c)] The space~$\omega_1$ of Example~\ref{omega1} has an
exponential~$2^{\omega_1}$ in $\Top$, and it is not boolean compact in
$\Top$, although it is boolean compact in $\Seq$ and in~$\CGH$.
\end{enumerate}
\end{corollary}

\begin{proof}
(a) Almost compact spaces satisfy $X \llz X$, as observed in
Section~\ref{subsec-top-exp}, and so do connected spaces, by
Corollary~\ref{top-cases}(b). So this follows from
Theorem~\ref{top-exponential} and Proposition~\ref{top-bc}. Compact
spaces are almost compact, and so is the space of
Example~\ref{countable-example}.

(b) Let $X$ be zero dimensional. If $X$ is boolean compact in~$\Top$,
then it is mildly compact by Proposition~\ref{top-bc}, and hence
compact, as observed after Definition~\ref{pc-def}. Conversely,
compact spaces are boolean compact in $\Top$ by (a).

(c) The space~$\omega_1$ is zero dimensional, and each point~$\alpha$
has the open neighbourhood $[0,\alpha] = [0,\alpha+1)$, which is
compact, being a closed subspace of the compact
space~$\omega_1+1$~\cite[Example~3.1.27]{engelking1989}.
Hence $2^{\omega_1}$ exists in $\Top$ by
Corollary~\ref{top-cases}(c), and
$\omega_1$, not being compact, is not boolean compact in $\Top$ by
(b). It is boolean compact in $\Seq$ and in $\CGH$, as observed after
Corollary~\ref{consequences}.
\end{proof}

The space~$\omega_1$ also shows that Theorem~\ref{clopen-projections}
does not extend to arbitrary topological spaces~$Y$ in place of the
spaces of~$\Cat$. With $Y$ the exponential~$2^{\omega_1}$ of $\Top$,
the set $\{(x,D) : x \notin D\}$ is clopen in the topological product
$\omega_1 \times Y$, because evaluation is continuous, and its
projection to~$Y$ is the complement of the point~$\omega_1$ of~$Y$,
which is not closed, because $\omega_1$ is not boolean compact
in~$\Top$. So this projection is not a clopen map, although $\omega_1$
is partition compact. For a space~$Y$ in~$\Cat$, on the other hand,
the topological product serves in Theorem~\ref{clopen-projections}(c)
as well as the product of~$\Cat$, because a set that is clopen in the
topological product is clopen in the finer product of~$\Cat$. Since
$\omega_1$ is boolean compact in $\Seq$ and in~$\CGH$, it follows that
the exponential~$2^{\omega_1}$ of $\Top$ lies outside these two
categories.

 By Corollary~\ref{top-bc-cases}(b), for a zero dimensional space,
boolean compactness in $\Top$ amounts to compactness, with no
countability hypothesis. In $\Seq$ and in $\CGH$ this fails, as
$\omega_1$ shows. It holds in $\QCB$, because QCB spaces are
Lindel\"of (Lemma~\ref{qcb-basic}(b)) and a Lindel\"of space is
boolean compact precisely when its zero dimensional reflection is
compact (Corollary~\ref{consequences}(c)).

\section{Motivation and further directions}\label{sec-discussion}

Our interest in the continuity of the quantifier $2^X \to 2$ comes
from the theory of computation and constructive mathematics,
specifically the recent paper~\cite{escardo2026}. In this section we
dare to draw on type theory, topos theory and constructive
mathematics, which most topologists will be unfamiliar with, in an
attempt to foster interaction between topology and these three fields.
This section will be deliberately sketchy, for the sake of brevity. It
probably deserves a full paper of its own. We will be rigorous, but at
the same time we will omit many details that a careful reader will
rightfully demand.

Topology and computation are connected by a dictionary due to
Smyth~\cite{smyth1983,smyth1992} (see also
Abramsky~\cite{abramsky1987} and Vickers~\cite{vickers1989}) in which,
in particular, data types correspond to spaces, semidecidable
properties correspond to open sets, and computable functions
correspond to continuous maps. Previous work~\cite{escardo2004}
extended this dictionary with the topological notion of compactness as
follows. We can identify the open sets of a space $X$ with the
continuous maps $X \to \Sierp$ to the Sierpi\'nski space~$\Sierp$,
which has one limit point~$\bot$ and one isolated point~$\top$. In
computation, $\Sierp$ serves as a space of results of semidecisions,
and, when $X$ is exponentiable in~$\Top$, the universal quantifier
$\Sierp^X \to \Sierp$ that sends $p$ to $\top$ exactly when
$p(x) = \top$ for all $x \in X$ is continuous if and only if $X$ is
compact~\cite{escardo2004,escardo2008},
\cite[Theorem~3.3]{escardo2020}. So a data type is ``computationally
compact'' if and only if we can semidecide whether a given
semidecidable property holds everywhere. Perhaps surprisingly, there
are infinite computationally compact
sets~\cite{escardo2004,escardo2008}. The above characterization of
compactness via continuity of universal quantification also holds in
the category of compactly generated
spaces~\cite[Section~8]{escardo2020}.

It is natural to ask what corresponds, topologically, to the data
types that admit a universal \emph{decision} procedure for any given
\emph{decidable}
property, where a property is decidable if and only
if both it and its complement are semidecidable. Such properties
correspond to \emph{clopen} sets, classified by the two-point discrete
space~$2$. The present paper investigates the resulting notion of
compactness in topology, whose constructive counterpart under the
dictionary is studied in~\cite{escardo2026}.

It is this question that led us to the investigations reported in this
paper: the answer is \emph{boolean compactness}, characterized as
partition compactness.  But this is only a partial answer, and in this
section we would like to outline a more complete answer, which
accounts for more data types than our categories of spaces can
interpret.

There are various type theories of interest. One of them is G\"odel's
system~T~\cite{goedel1958,escardo2013}, whose types are generated from
the type of natural numbers by forming function types, and can be
interpreted in e.g.\ our categories $\Seq$, $\QCB$ and $\CGH$,
precisely because they are cartesian closed and contain a natural
numbers object, the discrete space~$\N$.

But for the development of formal mathematics, as in
e.g.~Rocq~\cite{rocq}, Agda~\cite{agda} and Lean~\cite{lean4}, we also
need to be able to account for \emph{dependent types}, which are
families of types indexed by the elements of a type, and which require
the structure of a \emph{locally cartesian closed
  category}~\cite{hofmann1997,clairambault-dybjer2014}, and our
categories $\Seq$, $\QCB$ and $\CGH$ are not locally cartesian
closed~\cite[Section~5.3]{schroeder2021},
\cite[Section~9]{menni-simpson2002},
\cite{cagliari-mantovani-vitale1995}. A common solution is to embed
them into a larger category, in fact often a
topos~\cite{maclane-moerdijk1992}.
In our case, Johnstone's topological topos~\cite{johnstone1979},
which contains $\Seq$ and hence $\QCB$, is of particular interest.

\subsection{The topological topos}\label{subsec-topos}

The topological topos is the category of sheaves on a site whose
objects are the one-point space and~$\NInf$, and a sequential
space~$X$ is regarded as the sheaf of continuous maps from the objects
of the site into~$X$, which makes $\Seq$ a full reflective subcategory
of the topos~\cite[page~237 and Section~2]{johnstone1979}. We use
three properties of this inclusion. It preserves products, because it
has a left adjoint. It preserves the exponentials of~$\Seq$, by the
Yoneda lemma, because the objects of the site are sequential spaces.
And a discrete space remains the coproduct of its points in the
topos~\cite[Proposition~6.1]{johnstone1979}, so that the coproduct of
two copies of the one-point space in the topos, which interprets the
type~$2$, is the two-point discrete space.

We read the type theory of~\cite{escardo2026} in the topos in the
usual way, with types as objects and functions as
morphisms~\cite{hofmann1997,clairambault-dybjer2014}. The types that
concern us are sets in the sense of univalent type
theory~\cite{hottbook}, because totally separated types are
sets~\cite[Section~3.2]{escardo2026}, and the sets of univalent type
theory form a $\Pi W$-pretopos~\cite{rijke-spitters2015}.

Between $\Seq$ and the topos sits the category of
\emph{limit spaces},
which Johnstone calls subsequential spaces, and which are also known
as Kuratowski limit
spaces~\cite{hyland1979,bauer2000,menni-simpson2002,schroeder2021}. A
limit space is a set with a relation of convergence between sequences
and points such that every constant sequence converges to its value,
every subsequence of a sequence converging to a point converges to
that point, and a sequence converges to a point if each of its
subsequences has a subsequence converging to that point. A map of
limit spaces is continuous if it preserves convergent
sequences~\cite[pages~241--242]{johnstone1979}. The limit spaces are
the $\neg\neg$-separated objects of the topos. They form a quasitopos,
and in particular a locally cartesian closed category, whose
exponentials are those of the topos~\cite[page~238, Proposition~3.6
and Theorem~10.1]{johnstone1979}. A topological space is a limit space
under its convergent sequences, and a limit space in which every
sequence has at most one limit arises in this way from a sequential
space~\cite[page~242]{johnstone1979}, \cite{kisynski1960}.

\subsection{Boolean compact types in the topological topos}

We now return to the question of which data types admit a universal
decision procedure for decidable properties. A decidable property of
the elements of a type~$X$ is a function $p \colon X \to 2$.
Following~\cite[Definition~4.1]{escardo2026}, a type~$X$ is called
\emph{$\Sigma$-compact}\ (or compact for short) if, for every such~$p$, either $p$ has a
root, that is, a point~$x$ with $p(x) = 0$, which is then exhibited,
or $p(x) = 1$ for every~$x$. The letter~$\Sigma$ refers to the type
$\Sigma_{x : X}\,(p(x) = 0)$ of roots of~$p$. Forgetting the root
gives a universal decision procedure, which determines, for every~$p$,
whether $p(x) = 1$ for every~$x$, and this amounts to the existence of
a function $2^X \to 2$ with the values of the universal
quantifier~$A_X$. Constructively, this is weaker, because
$\Sigma$-compactness finds a root of~$p$ or determines that there is
none, whereas a universal decision procedure only determines whether
there is none. But here we reason classically about the topological
topos, where the two notions agree for the spaces that we consider,
because we can use the axiom of choice to choose a root for each~$p$
that has one, as we now explain.

The sequential spaces give the first part of the answer. Let $X$ be a
sequential space, regarded as an object of the topos. By the
properties of the inclusion recalled in the previous subsection, the
object~$2^X$ of the topos is the space~$2^X$ of~$\Seq$, and the
morphisms $2^X \to 2$ of the topos are the continuous maps. So $X$
admits a universal decision procedure precisely when $A_X$ is
continuous, that is, precisely when $X$ is boolean compact as a space.
In this case, the space~$2^X$ is discrete (Theorem~\ref{main}). By the
axiom of choice, we can choose a root for each~$p$ that has one, and
this choice is continuous in~$p$, because every function defined on a
discrete space is continuous. Hence $X$ is $\Sigma$-compact precisely
when it is boolean compact.

The answer covers every totally separated type, because the totally
separated objects of the topological topos are precisely the totally
separated sequential spaces. Indeed, every totally separated type is
$\neg\neg$-separated, in the sense that its equality is
$\neg\neg$-stable~\cite[Section~3.2]{escardo2026}, which in the topos
says that it is a $\neg\neg$-separated object, that is, a limit space.
So a totally separated type is a limit space whose continuous maps
into~$2$ separate the points. In such a limit space, a sequence has at
most one limit, because a continuous map into~$2$ eventually takes,
along a convergent sequence, the value that it has at each limit of
the sequence, and hence the limit space is a totally separated
sequential space. Conversely, for a totally separated sequential
space~$X$, the evaluation map $X \to 2^{2^X}$ is injective, hence a
monomorphism in~$\Seq$. The inclusion into the topos preserves
monomorphisms and exponentials, so this evaluation map is monic in the
topos, which says that $X$ is a totally separated type. Hence the
$\Sigma$-compact totally separated types of~\cite{escardo2026},
interpreted in the topological topos, are precisely the totally
separated sequential spaces that are partition compact.

Every type has a totally separated reflection, and a type admits a
universal decision procedure precisely when its reflection
does~\cite[Sections~3.2 and~4.4]{escardo2026}, that is, precisely when
its reflection is a partition compact space, so that this answer
covers every type. For a sequential space~$X$, this reflection is the
quotient of~$X$ that identifies two points when every clopen set
containing one of them contains the other. The reason is that the
reflection is constructed as the image of the evaluation map
$X \to 2^{2^X}$~\cite[Section~3.2]{escardo2026}, that the
space~$2^{2^X}$ is totally separated, and hence Hausdorff, by
Lemma~\ref{function-spaces}, and that the image in the topos of a
continuous map of sequential spaces into a Hausdorff sequential space
is its set-theoretic image with the quotient
topology~\cite[Corollary~6.4]{johnstone1979}. Accordingly, a space is
partition compact if and only if this quotient of it is partition
compact, as shown directly in~\cite[Theorem~3]{staum1974}. The
quotient is a different construction from the zero dimensional
reflection~$\Z X$, which keeps the points of $X$ and changes its
topology.

The introduction of~\cite{escardo2026} makes three statements that we
now discuss in turn. The first statement is that, in the topological
topos, a closed subtype of a simple type is $\Sigma$-compact exactly
when the corresponding space is compact in the sense of topology, with
reference to~\cite{escardo2008,longley-normann2015}. The simple types
are the types of system~T, and they are interpreted in the topological
topos as the Kleene--Kreisel spaces (Section~\ref{subsec-kk}), because
the type of natural numbers is the discrete space~$\N$, again
by~\cite[Proposition~6.1]{johnstone1979}, and the inclusion of $\Seq$
preserves exponentials. So the first statement is given by
Theorem~\ref{kk-characterization}: a closed subspace of a finite
product of Kleene--Kreisel spaces is boolean compact precisely when it
is compact, in which case, if it is nonempty, it is a retract of the
Cantor space. Such a retraction gives the roots directly, without
choosing them, because the Cantor type is $\Sigma$-compact in the
topological topos~\cite[Remark~4.12]{escardo2026} and
$\Sigma$-compactness passes to
retracts~\cite[Theorem~4.8(4)]{escardo2026}.

The second statement is that $\Sigma$-compactness of types is faithful
to compactness of spaces only for the types that are totally
separated. Indeed, for a sequential space, $\Sigma$-compactness
depends only on its clopen sets, so that, for example, every connected
space, such as the real line, is $\Sigma$-compact. Among the totally
separated types, Theorems~\ref{main-seq}, \ref{main-qcb}
and~\ref{main-cgh} give further conditions under which a boolean
compact space is compact. Total separatedness alone does not ensure
this: the spaces of Examples~\ref{omega1} and~\ref{countable-example}
are totally separated and boolean compact, and hence $\Sigma$-compact,
and they are not compact. The $\Sigma$-compact totally separated types
that~\cite{escardo2026} constructs from Brouwer codes are retracts of
the Cantor type~\cite[Section~6.2]{escardo2026}, and hence they are
compact as spaces.

The third statement is that, in the topological topos, discrete
$\Sigma$-compact types are finite, where a type is
\emph{discrete} if it has decidable equality. A
discrete type is a limit space whose convergent sequences are
eventually constant, that is, a discrete space, and a discrete space
is partition compact precisely when it is finite.

For a limit space~$X$ in general, the proof of Theorem~\ref{main} can
be adapted, with $\NInf$ as the only generating space, to show that
$X$ is $\Sigma$-compact precisely when every partition of $X$ into
open sets is finite, where a subset of~$X$ is open if every sequence
converging to a point of it is eventually in it.

The same reading is available in a second model, function
realizability~\cite{kleene-vesley1965,bauer2000,van-oosten2008}, with
realizers that are arbitrary elements of Kleene's second algebra. The
QCB spaces that are~$T_0$ form a full subcategory of the modest sets
over Kleene's second algebra, with the same finite products, countable
coproducts and exponentials~\cite[Corollary~4.2.24, Theorem~4.2.25 and
the proof of Proposition~4.2.27]{bauer2000}. So the argument above
applies there as well, and the $T_0$ QCB spaces that are
$\Sigma$-compact in that model are again the partition compact spaces.

This section is an outline of these ideas, and we hope that it will
interest topologists, topos theorists, computer scientists and
logicians in developing them further.

\section*{Acknowledgement}

Ruxandra Icleanu was funded by an internship at the School of Computer
Science of the University of Birmingham, UK. We thank Prof.\ Matthew
Leeke for providing this opportunity.

\phantomsection 

\clearpage
\pdfbookmark[1]{Contents}{contents}
\tableofcontents

\clearpage
\phantomsection \addcontentsline{toc}{section}{Index of definitions}
\section*{Index of definitions}
\columnsep=35pt
\begin{multicols}{2}
\parindent=0pt \parskip=0pt plus .3pt \raggedright
\makeatletter \let\item\@idxitem \makeatother
\item almost compact space, \hyperpage{7}

  \indexspace

  \item boolean compact space, \hyperpage{12}
    \subitem in $\Top$, \hyperpage{24}

  \indexspace

  \item category with compact generating spaces, \hyperpage{5}
  \item $\CGH$, \hyperpage{6}
  \item clopen map, \hyperpage{11}
  \item clopen set, \hyperpage{4}
  \item $\Clopen(X)$, \hyperpage{4}
  \item compact space, \hyperpage{7}
  \item compact-open topology, \hyperpage{6}
  \item compactly generated space, \hyperpage{6}
  \item compactly zero dimensional space, \hyperpage{19}
  \item core-compact space, \hyperpage{22}
  \item countably compact space, \hyperpage{7}

  \indexspace

  \item decidable property, \hyperpage{27}
  \item discrete type, \hyperpage{29}

  \indexspace

  \item $\Gen$-generated space, \hyperpage{4}
  \item generating space, \hyperpage{5}

  \indexspace

  \item $H$-closed space, \hyperpage{10}

  \indexspace

  \item (K), condition, \hyperpage{16}
  \item $k$-ification, \hyperpage{6}
  \item $k$-space, \hyperpage{6}
  \item Kleene--Kreisel space, \hyperpage{19}

  \indexspace

  \item limit space, \hyperpage{28}
  \item Lindel\"of space, \hyperpage{7}

  \indexspace

  \item mildly compact space, \hyperpage{8}
  \item mildly countably compact space, \hyperpage{8}
  \item Mr\'owka--Isbell space, \hyperpage{25}

  \indexspace

  \item $\NInf$, \hyperpage{4}
  \item network, \hyperpage{17}

  \indexspace

  \item partition compact space, \hyperpage{8}
  \item probe, \hyperpage{4}
  \item productive class, \hyperpage{4}
  \item pseudocompact space, \hyperpage{7}

  \indexspace

  \item $\QCB$, \hyperpage{6}
  \item QCB space, \hyperpage{6}

  \indexspace

  \item $\Seq$, \hyperpage{6}
  \item sequential coreflection, \hyperpage{5}
  \item sequential space, \hyperpage{5}
  \item sequentially compact space, \hyperpage{7}
  \item sequentially open set, \hyperpage{5}
  \item sequentially zero dimensional space, \hyperpage{16}
  \item $\Sigma$-compact type, \hyperpage{28}

  \indexspace

  \item tip, \hyperpage{25}
  \item $\Top$, \hyperpage{2}
  \item $\Top_\Gen$, \hyperpage{4}
  \item totally separated space, \hyperpage{4}

  \indexspace

  \item universal quantifier $A_X$, \hyperpage{12}

  \indexspace

  \item $Z$-pseudocompact space, \hyperpage{7}
  \item zero dimensional space, \hyperpage{4}
  \item zero dimensionally way below, $\llz$, \hyperpage{22}
  \item $\Z X$, zero dimensional reflection, \hyperpage{4}
\end{multicols}

\end{document}